\documentclass[11pt,reqno]{amsart}
\usepackage[T1]{fontenc}
\usepackage{lmodern,amsmath,amssymb,mathtools,microtype}
\usepackage{listings}
\usepackage[hidelinks]{hyperref}
\hypersetup{pdftitle={A dimension-independent gap for harmonic measure},pdfauthor={Matthew J. Colbrook and Siavash Sadeghi}}
\numberwithin{equation}{section}
\newtheorem{theorem}{Theorem}[section]
\newtheorem{lemma}[theorem]{Lemma}
\newtheorem{prop}[theorem]{Proposition}
\newtheorem{cor}[theorem]{Corollary}
\theoremstyle{remark}

\newcommand{\R}{\mathbb R}
\newcommand{\E}{\mathbb E}
\newcommand{\Prob}{\mathbb P}
\newcommand{\bdim}{\overline{\dim}_{\mathrm H}}
\newcommand{\tr}{\operatorname{tr}}
\newcommand{\cof}{\operatorname{cof}}
\newcommand{\capn}{\operatorname{cap}}
\newcommand{\1}{\mathbf 1}
\newcommand{\supp}{\operatorname{supp}}
\newcommand{\dist}{\operatorname{dist}}

\DeclareMathOperator{\diver}{div}

\title[A dimension-independent gap for harmonic measure]{A dimension-independent gap for harmonic measure}
\author{Matthew J. Colbrook}
\address[Matthew J. Colbrook]{Centre for Mathematical Sciences,
  University of Cambridge, Wilberforce Road, Cambridge CB3 0WA, United Kingdom}
\email{m.colbrook@damtp.cam.ac.uk}
\author{Siavash Sadeghi}
\address[Siavash Sadeghi]{Department of Mathematics and Statistics, University of Reading,
  Whiteknights, Reading RG6 6AX, United Kingdom}
\email{s.sadeghi@pgr.reading.ac.uk}
\date{7 December 2026}
\thanks{Zenodo DOI: 10.5281/zenodo.24934027.}
\begin{document}
\begin{abstract}
Let \(D_d\) be the supremum of the upper Hausdorff dimension of harmonic measure over domains in \(\R^d\). We prove that \(D_3<102/49\) and that \(D_d<d-1+e^{-2}\) for \(d\ge4\). In particular, Bourgain's constant \(d-D_d\) is bounded away from zero for all \(d\ge3\). An argument with supporting paraboloids gives \(D_d\le d-2/3<d-1/(d-1)\) for every \(d\ge3\). Thus Bishop's conjectured upper bound holds strictly in all these dimensions. The sharper bounds follow from scalar inequalities for the maximum of the heat regularisation of \(1-u_K\) over balls of increasing radius, where \(u_K\) is the equilibrium potential of a compact nonpolar set \(K\). In dimension three we also use interval arithmetic to verify an inequality for a cubic polynomial. A two-point distribution shows that \(e^{-2}\) is the smallest asymptotic upper bound for \(D_d-(d-1)\) obtainable from these scalar inequalities. For every compact nonpolar set \(E\subset\R^d\), \(d\ge3\), we construct self-similar sets \(K_j\) with disjoint first-generation balls such that \(\capn K_j\to\capn E\) and the normalised equilibrium measures \(\mu_{K_j}\) converge weakly to \(\mu_E\). The measures \(\mu_{K_j}\) are exact dimensional, and their dimensions \(s_j\) satisfy \(\liminf_j s_j\ge\bdim\mu_E\).
\end{abstract}
\maketitle

\section{Introduction}
How large can the Hausdorff dimension of harmonic measure be on a domain in \(\R^d\)? For a bounded Lipschitz domain the dimension is \(d-1\), since harmonic measure and surface measure are mutually absolutely continuous by Dahlberg's theorem \cite{Dahlberg}. For general domains the boundary can have dimension \(d\), and harmonic measure can have dimension strictly greater than \(d-1\) when \(d\ge3\).

Let \(\Omega\subsetneq\R^d\) be a domain, and let \(\tau_\Omega\) be the first exit time of Brownian motion \(X\) started at \(x\in\Omega\). Harmonic measure with pole \(x\) is given by \(\omega_\Omega^x(A)=\Prob^x(\tau_\Omega<\infty,\,X_{\tau_\Omega}\in A)\) for Borel sets \(A\). For a nonzero finite Borel measure \(\nu\), its upper Hausdorff dimension is
\[
 \bdim\nu=\inf\{\dim_{\mathrm H} A:\ A\subset\R^d\text{ Borel},\
                      \nu(\R^d\setminus A)=0\}.
\]
Let \(D_d\) be the supremum of \(\bdim\omega_\Omega^x\) over all domains \(\Omega\) and poles \(x\) for which \(\omega_\Omega^x\ne0\). The difference \(b_d=d-D_d\) is Bourgain's constant. By the strong maximum principle, harmonic measures with different poles in the same domain are mutually absolutely continuous. Restricting the supremum to bounded domains gives the same \(D_d\), by exhaustion (Section~\ref{sec:entropy}).

Jones and Wolff proved that planar harmonic measure has upper Hausdorff dimension at most one \cite{JW}. The disc attains this bound, so \(D_2=1\). In higher dimensions Bourgain proved \(D_d<d\) \cite{Bourgain}. Wolff constructed snowflakes in \(\R^3\) whose harmonic measure has dimension greater than two \cite{Wolff}. In every dimension \(d\ge3\), Lewis, Verchota and Vogel constructed snowflakes for which harmonic measure on each side has dimension greater than \(d-1\) \cite[Corollary~2]{LVV}. Thus \(0<b_d<1\) for \(d\ge3\).

Bishop conjectured the upper bound \(D_d\le d-1/(d-1)\) \cite[Conjecture~7]{Bishop}. Tolsa \cite[discussion following Question~6.5]{Tolsa} attributes to Bishop and Jones the stronger conjecture \(b_d=1/(d-1)\) (see also \cite{Jones}). Badger and Genschaw gave the first explicit numerical bounds in dimensions three and four, \(b_3\ge 10^{-15}\) and \(b_4\ge 2\cdot10^{-26}\) \cite[Theorem~1.2]{BG}. Albert, Badger and Genschaw improved these bounds to \(10^{-5}\) and \(10^{-7}\), respectively, and proved \(b_d\ge(d-1)^{-(2d+6.12\sqrt d)}\) for every \(d\ge3\) \cite[Theorems~1.1 and~7.2]{ABG}.

Our first theorem gives a lower bound for \(b_d\) that is independent of \(d\).
\begin{theorem}\label{th:uniform}
For every \(d\ge3\), \(D_d\le d-2/3\).
\end{theorem}
Since \(2/3>1/(d-1)\) for every \(d\ge3\), Theorem~\ref{th:uniform} proves Bishop's inequality and rules out its sharpness in every such dimension. The bound \(b_d\ge2/3\) also answers the question of Albert, Badger and Genschaw about an exponential lower bound on \(b_d\) for large \(d\) \cite[Challenge~6]{ABG}. A second argument gives the following estimates.

\begin{theorem}\label{th:main}
The supremum \(D_d\) satisfies
\[
                    D_3<\frac{102}{49},\qquad
                    D_d<d-1+e^{-2}\quad(d\ge4).
\]
More precisely, if \(m=d-1\ge3\), \(a=e^{-2}\), and \(t_m\) is the positive root of
\[
                    (1+a+2a/m)t_m^2+t_m-a=0,
\]
then \(D_d\le d-2+(1-t_m)^{-1}\).
\end{theorem}

In dimension three the predicted equality would give \(D_3-2=1/2\), whereas Theorem~\ref{th:main} gives \(D_3-2<4/49\). Together with the snowflake examples, the theorem gives
\[
                    1-e^{-2}<b_d<1\qquad(d\ge3).
\]
Taking products with \(\R\) gives \(D_{d+1}\ge D_d+1\) \cite[(1.4)]{ABG}. Hence \(b_d\) is nonincreasing and converges to a limit in \([1-e^{-2},b_3]\). The exact values of this limit and of \(D_3\) remain open. For each \(d\ge2\), Guill\'en-Mola constructed a domain in \(\R^d\) whose harmonic measure has upper packing dimension \(d\) \cite[Theorem~1.1]{GM}.

Carleson used entropy to study harmonic measure on planar four-corner Cantor sets \cite[\S4]{Carleson}. Makarov observed that restricting to domains with Cantor boundary gives the same supremum for the dimension of planar harmonic measure \cite[\S5, discussion following Theorem~5.1]{Makarov}. In dimensions \(d\ge3\) we approximate each compact nonpolar set by self-similar sets. The approximation controls both capacity and the dimension of the normalised equilibrium measure.

Let \(\capn E\) denote the Newtonian capacity of a compact set \(E\) and, when \(\capn E>0\), let \(\mu_E\) denote its equilibrium measure normalised to have mass one. A measure \(\nu\) is \emph{exact dimensional} with dimension \(s\) if \(\log\nu(B(x,r))/\log r\to s\) as \(r\downarrow0\) for \(\nu\)-almost every \(x\).

The self-similar sets used below are attractors \(K\) of finitely many homotheties \(S_i(x)=z_i+r_i x\) with \(0<r_i<1\). We require a ball \(B\) centred at the origin such that
\begin{equation}\label{eq:separation}
 K\subset B/2,\qquad
 S_i(2\overline B)\subset B,\qquad
 S_i(2\overline B)\cap S_k(2\overline B)=\varnothing\quad(i\ne k).
\end{equation}
Here \(aB\) denotes the concentric ball with radius multiplied by \(a\).

\begin{theorem}\label{th:approx}
Let \(d\ge3\) and let \(E\subset\R^d\) be compact and nonpolar. There exist nonpolar self-similar sets \(K_j\) satisfying \eqref{eq:separation} whose normalised equilibrium measures \(\mu_{K_j}\) are exact dimensional. If \(s_j\) denotes the dimension of \(\mu_{K_j}\), then
\[
 \capn K_j\longrightarrow\capn E,\qquad
 \mu_{K_j}\rightharpoonup\mu_E,\qquad
 \liminf_{j\to\infty}s_j\ge\bdim\mu_E .
\]
The ball \(B\) can be chosen independently of \(j\). Given any sequence \(A_j\ge2\) tending to infinity, the maps \(S_{j,i}\) defining \(K_j\) can be chosen so that the closed balls \(S_{j,i}(A_j\overline B)\) are pairwise disjoint and contained in \(B\).

Consequently \(D_d=\sup_K\bdim\mu_K\), where \(K\) ranges over the nonpolar self-similar sets satisfying \eqref{eq:separation} for which \(\mu_K\) is exact dimensional. The same identity holds for any fixed \(A\ge2\) in place of \(2\) in \eqref{eq:separation}.
\end{theorem}

\medskip
\noindent{\textbf{Outline of the proofs.}}
To bound \(D_d\) it suffices to bound \(\bdim\mu_K\) for compact nonpolar \(K\) (Lemma~\ref{lem:reduce}). Let \(u_K\) be the equilibrium potential and \(e_K=(\capn K)\mu_K\) the capacitary measure. Since \(\Delta(1-u_K)=e_K\), the Laplacian of \(v=e^{\rho^2\Delta}(1-u_K)\) is \(e^{\rho^2\Delta}e_K\), the density obtained by smoothing \(e_K\) at scale \(\rho\).

For the first bound we consider paraboloids touching the graph of \(v\) from above. At a contact point, a paraboloid of opening \(\alpha\) gives \(|\nabla v|^2/v\le2\alpha\). Integrating the area formula for the map from contact points to vertices over the openings gives
\[
 \frac12\int\psi\,\frac{|\nabla v|^2}{v}
 \le \int\psi\,(\Delta v)\log(\Delta v)+o\bigl(\log(1/\rho)\bigr)
\]
for each nonnegative smooth cutoff \(\psi\) of compact support. If \(d-1<s<\bdim\mu_K\), there is a compact set \(F\) of positive \(e_K\)-measure on which \(e_K(B(y,r))=O_y(r^s)\) as \(r\downarrow0\). Let \(\delta=d-s\). Take \(\psi=1\) near \(F\) and divide by \(e_K(F)\log(1/\rho)\). We first let \(\rho\downarrow0\) and then shrink the support of \(\psi\) to \(F\). By Lemma~\ref{lem:marks} the left side has lower limit at least \((2-\delta)/2\) and the right side has upper limit at most \(\delta\). Hence \((2-\delta)/2\le\delta\), giving the gap of \(2/3\).

For the sharper bound, Theorem~\ref{th:approx} allows us to consider self-similar sets whose defining balls are arbitrarily far apart relative to their radii. Let \(n=\nabla v/|\nabla v|\) at noncritical points. Here \(\diver n\) is the sum of the signed principal curvatures of the level surface. We use the rescaled curvature \(h=-(v/|\nabla v|)\diver n\). If \(\mu_K\) has dimension \(s>d-1\), the weighted mean of \(h\) has lower limit at least \((s-d+1)/(s-d+2)\) as \(\rho\downarrow0\) (Section~\ref{sec:trim}). To bound the mean from above, consider a closed ball of radius \(r\) on which \(v\) attains its maximum at \(x\). Its boundary is tangent to the level surface at \(x\), and its centre is \(x-rn(x)\). Integrating the area formula for this map over \(r\) gives inequalities for weighted averages of functions of \(h\) (Section~\ref{sec:ball}). Two choices of weight give the bounds of Theorem~\ref{th:main}. A probability measure supported on two points gives the sharp asymptotic constant for these inequalities (Section~\ref{sec:scalar}).

The proof of Theorem~\ref{th:approx} is in Section~\ref{sec:period}. A set of small positive \(\mu_E\)-measure can determine the upper Hausdorff dimension of \(\mu_E\). We choose smaller contraction ratios near such a set. The corresponding pieces can then account for most of the mean logarithmic contraction even when their total equilibrium mass is small. To estimate their masses, we compare the first hitting points of the same Brownian path on \(E\) and on its self-similar approximation.

\medskip
\noindent{\textbf{Acknowledgements.}}
We gratefully acknowledge the David Crighton Fund for providing a fellowship supporting SS's visit to MJC in Cambridge. SS was funded by the UK Engineering and Physical Sciences Research Council (EPSRC) through a PhD
Studentship. MJC also thanks the Isaac Newton Institute for Mathematical Sciences, Cambridge,
for its hospitality and support during the programme Geometric spectral theory and applications.
This work was supported by EPSRC grant EP/Z000580/1.

\medskip
\noindent{\textbf{AI Declaration.}}
During this work, we used OpenAI’s ChatGPT 5.6 and ChatGPT 6 to discuss selected intermediate calculations and possible simplifications. After we had established the supporting-paraboloid comparison, ChatGPT 5.6 assisted with the expansion of the scalar determinant bound and checks of the parameter calculations in Proposition 3.2.

For the sharper bounds, we supplied ChatGPT 6 with the scalar functional in (5.1) and used it to explore candidate weights and rational parameters for the three-dimensional estimate in Section 6.2. It assisted with the cubic expansion in \(p=ht\) in (6.5). It also suggested testing distributions supported at values of \(h\) where the integral term in (5.1) vanishes. We developed this suggestion into the two-point distribution used in Theorem 6.3 and established the resulting limitation of the scalar inequalities.

ChatGPT 6 also assisted with debugging the interval-arithmetic code in Appendix A. We specified the inequality required by the analytic argument and checked that the certificate covers the full parameter range and provides a uniform positive margin. We carried out the passage from this certificate to the strict dimension bound, including the estimates for the cutoff weights.

We developed the heat-regularisation framework, the supporting-paraboloid and expanding-ball arguments, and their localisation and limiting steps. We also developed the variable-contraction construction, comparison of Brownian hitting distributions, and entropy argument proving Theorem 1.3. We assessed and revised the model suggestions and verified the proofs and computations. Responsibility for the results, code and final manuscript rests entirely with the authors.

\section{Equilibrium potentials and dimension}\label{sec:entropy}
Throughout the proof \(d\ge3\), \(m=d-1\), and \(q=d-2\). Logarithms are natural except in Section~\ref{sec:period}, where they are to base two. We normalise the Newtonian kernel \(\Phi(x)=c_d|x|^{-q}\) by \(-\Delta\Phi=\delta_0\). For a finite positive measure \(\nu\), its potential is \(\Phi*\nu\) and its Newtonian energy is
\[
 I(\nu)=\iint \Phi(x-y)\,d\nu(x)\,d\nu(y).
\]
For a compact set \(K\) of positive Newtonian capacity, let \(e_K\) denote its capacitary measure and \(\mu_K=e_K/\capn K\) its normalised equilibrium measure. The equilibrium potential \(u_K=\Phi*e_K\) is at most one everywhere and equals one quasi-everywhere on \(K\), that is, outside a set of capacity zero \cite[Ch.~II]{Landkof}. Since \(e_K(K)=\capn K\) and a measure of finite energy gives zero mass to sets of capacity zero, \(I(\mu_K)=1/\capn K\).

Let \(\nu\) be a nonzero finite Borel measure on \(\R^d\). The formula for the upper Hausdorff dimension of a probability measure \cite[Theorem~2.3]{Heurteaux}, applied to \(\nu/\nu(\R^d)\), gives
\begin{equation}\label{eq:local-dimension}
 \bdim\nu=\operatorname*{ess\,sup}_{y\in\R^d}
       \liminf_{r\downarrow0}\frac{\log\nu(B(y,r))}{\log r},
\end{equation}
where the essential supremum is taken with respect to \(\nu\). In particular, if \(\bdim\nu>s\), the points \(y\) for which \(\nu(B(y,r))\le r^s\) at all sufficiently small radii form a set of positive \(\nu\)-measure.

\begin{lemma}\label{lem:reduce}
If \(\bdim\mu_K\le s\) for every compact nonpolar \(K\), then \(D_d\le s\).
\end{lemma}
\begin{proof}
Fix \(0<t<\bdim\omega_\Omega^x\). By \eqref{eq:local-dimension}, there is an integer \(j\) such that \(\omega_\Omega^x(B(y,r))\le r^t\) for every \(0<r<1/j\) on a set of boundary points \(y\) of positive exit measure. Cover \(\partial\Omega\) by countably many closed balls that exclude \(x\). By inner regularity, one ball contains a compact subset \(F\) of these points with positive exit measure. The density estimate for Hausdorff measure \cite[Theorem~6.9(1)]{Mattila} implies that \(\omega_\Omega^x|_F\) gives zero mass to every set of Hausdorff dimension less than \(t\). A Brownian path that exits \(\Omega\) on \(F\) hits \(F\) for the first time at its exit point. Hence the unrestricted distribution of the first hit of \(F\) from \(x\) dominates \(\omega_\Omega^x|_F\).

Since Brownian motion from \(x\) hits \(F\) with positive probability, \(F\) is nonpolar. The ball containing \(F\) excludes \(x\), so \(x\) belongs to the unbounded component of \(\R^d\setminus F\). By the strong maximum principle, the distributions of the first hit of \(F\) from points in this component have the same null sets. Suppose now that the starting point is uniform on a sphere of radius \(R\) enclosing \(F\). Conditional on hitting \(F\), the distribution of the hitting point is \(\mu_F\) \cite[Theorems~3.50 and~8.33]{MP}. The uniform probability measure on the sphere has potential \(c_dR^{-q}\) throughout the enclosed ball. Averaging the hitting probability \(\Phi*e_F\) over the sphere therefore gives \(c_dR^{-q}\capn F\), so the unconditioned distribution of the hitting point is \(c_dR^{-q}e_F\). It follows that \(\omega_\Omega^x|_F\ll e_F\). Every set of full \(e_F\)-measure thus has positive \(\omega_\Omega^x|_F\)-measure and hence Hausdorff dimension at least \(t\). The hypothesis gives \(t\le\bdim\mu_F\le s\). Letting \(t\uparrow\bdim\omega_\Omega^x\) proves the lemma.
\end{proof}

Exhaustion by bounded domains preserves the supremum \(D_d\). For each integer \(R>|x|\), the law of exits from \(\Omega\) before Brownian motion hits \(\partial B(0,R)\) is dominated by the exit law of the component of \(\Omega\cap B(0,R)\) containing \(x\). Every path up to a finite exit time is bounded, so the restricted laws increase to \(\omega_\Omega^x\). The union of a full-measure set for each bounded-domain law consequently has full \(\omega_\Omega^x\)-measure, and its Hausdorff dimension is the supremum of the dimensions of those sets.

Fix a compact nonpolar set \(K\). In this section and Section~\ref{sec:parab}, \(\mu=e_K\) has mass \(M=\capn K\). At length scale \(\rho>0\) we regularise \(1-u_K\) using the heat semigroup \(P_t=e^{t\Delta}\) at time \(t=\rho^2\). Define
\[
 \begin{gathered}
 v_0=1-\Phi*\mu,\qquad v=P_t v_0,\qquad f=\Delta v=P_t\mu,\\
 H=D^2v,\qquad g=|\nabla v|,\qquad W=g^2/v.
 \end{gathered}
\]
Thus \(0<v\le1\) and \(f>0\). The equilibrium energy identity and \(L^2\)-contraction under the heat flow give \(\int g^2\le M\). Unless otherwise indicated, integrals of these functions are with respect to Lebesgue measure on \(\R^d\). At each point where \(g>0\), let \(n=\nabla v/g\) be the unit normal to the level surface of \(v\). The second derivative in this direction is \(H_{nn}=n^THn\). We set \(H_{nn}=0\) on the critical set, which has zero volume because \(v\) is real analytic and nonconstant.

When \(\bdim\mu>s\), the local dimension formula gives a set of positive \(\mu\)-measure on which \(\mu(B(y,r))=O_y(r^s)\). Near a compact subset of these points, the following lemma bounds the integrals of \(W\) and \(H_{nn}\) from below and that of \(f\log f\) from above. The first dimension bound uses only the estimates for \(W\) and \(f\log f\).
\begin{lemma}\label{lem:marks}
Let \(d-1<s<d\), and let \(F\subset K\) be compact with \(\mu(F)>0\). Suppose \(\Phi*\mu(y)=1\) and \(\mu(B(y,r))\le C_y r^s\) for every \(y\in F\) and all sufficiently small \(r>0\). Choose \(0\le\psi\le1\) smooth and compactly supported, equal to one near \(F\), with support in an open set \(U\) such that \(\mu(\overline U\setminus F)\le\epsilon\). Let \(\ell=\log(1/\rho)\) and \(\delta=d-s\). Then
\begin{align*}
 \liminf_{\rho\downarrow0}\ell^{-1}\int\psi W&\ge(2-\delta)\mu(F),\\
 \liminf_{\rho\downarrow0}\ell^{-1}\int\psi H_{nn}&\ge(1-\delta)\mu(F)-\epsilon,\\
 \limsup_{\rho\downarrow0}\ell^{-1}\int\psi f\log f&\le\delta\mu(F)+d\epsilon .
\end{align*}
\end{lemma}
\begin{proof}
For \(y\in F\), the estimate on \(\mu(B(y,r))\) and a sum over dyadic annuli give \(P_b\mu(y)\le C_y b^{-\delta/2}\) for small \(b>0\). Since \(\partial_b P_bv_0=P_b\mu\) and \(P_b\Phi\uparrow\Phi\) as \(b\downarrow0\), the equality \(\Phi*\mu(y)=1\) gives
\(P_t v_0(y)=\int_0^t P_b\mu(y)\,db\).
For each \(z\in\R^d\), the heat kernel at time \(t\) centred at \(y+\sqrt2\rho z\) is bounded by \(C_z\) times the kernel at time \(2t\) centred at \(y\). The bound for the magnitude of its gradient has the additional factor \(1/\rho\). Integrating these bounds against \(\mu\) and \(v_0\,dx\), both nonnegative, gives the following estimates at \(y+\sqrt2\rho z\).
\begin{equation}\label{eq:mark}
 f\le C_{y,z}\rho^{-\delta},\qquad
 v\le C_{y,z}\rho^{2-\delta},\qquad
 g\le C_{y,z}\rho^{1-\delta}.
\end{equation}
Integrating \(\Delta(v\log v-v)=f\log v+W\) against \(\psi\) gives \(\int\psi W=-\int\psi f\log v+O_\psi(1)\), since \(v\log v-v\) is bounded. If \(Z\) is a standard normal vector in \(\R^d\), the heat kernel gives
\[
 \int \varphi f\,dx=\int \E[\varphi(y+\sqrt2\rho Z)]\,d\mu(y)
\]
for every nonnegative measurable \(\varphi\). For fixed \(y\in F\) and \(z\in\R^d\), we have \(\psi(y+\sqrt2\rho z)=1\) for all sufficiently small \(\rho\). At these points \eqref{eq:mark} gives \(\liminf_{\rho\downarrow0}(-\log v)/\ell\ge2-\delta\). The first estimate follows from Fatou's lemma since \(-\log v\ge0\). To estimate \(H_{nn}\), we use the identity
\[
 \diver\big(\nabla v\log\sqrt{g^2+\eta^2}\big)
 = f\log\sqrt{g^2+\eta^2}
       +\frac{g^2}{g^2+\eta^2}H_{nn}.
\]
Integrate against \(\psi\). The integral involving \(\nabla\psi\) is bounded uniformly in \(t\) and \(0<\eta\le1\), since \(g|\log\sqrt{g^2+\eta^2}|\le C(1+g^2)\). For fixed \(t\), dominated convergence applies to the term containing \(H_{nn}\) as \(\eta\downarrow0\). The negative logarithm increases and is bounded below on the support of \(\psi\), so monotone convergence gives \(\int\psi H_{nn}=-\int\psi f\log g+O_\psi(1)\). Globally \(g\le C/\rho\), hence \(-\log g/\ell\ge-1-o(1)\). At \(y+\sqrt2\rho z\) with \(y\in F\), \eqref{eq:mark} improves the lower limit to \(1-\delta\). For \(y\notin\bar U\) the cutoff at \(y+\sqrt2\rho z\) eventually vanishes. Fatou's lemma therefore gives the second estimate, since \(\mu(\bar U\setminus F)\le\epsilon\). For the third estimate, the global heat kernel bound gives \(\log^+ f/\ell\le d+o(1)\), while \eqref{eq:mark} bounds the upper limit at \(y+\sqrt2\rho z\) by \(\delta\) for \(y\in F\). The reverse Fatou inequality now gives the third estimate.
\end{proof}

\section{Supporting paraboloids}\label{sec:parab}
Savin used the area formula to compare the measure of the vertices of sliding paraboloids with that of their contact points \cite[Lemma~2.1]{Savin}. We integrate this comparison over the openings of the paraboloids. The resulting entropy inequality, together with the local estimates of Section~\ref{sec:entropy}, gives the bound for \(D_d\).
\begin{lemma}[Localised entropy comparison]\label{lem:parab-entropy}
For every fixed nonnegative \(\psi\in C_c^\infty(\R^d)\), as \(\rho\downarrow0\),
\begin{equation}\label{eq:parab-entropy}
 \tfrac12\int\psi W\le\int\psi f\log f+o(\ell),
 \qquad \ell=\log(1/\rho).
\end{equation}
\end{lemma}

\begin{proof}[Proof of Theorem~\ref{th:uniform}]
Suppose \(\bdim\mu>s>d-1\). The local dimension formula, the equality \(\Phi*\mu=1\) quasi-everywhere on \(K\), and inner regularity give a compact set \(F\) of positive mass satisfying the hypotheses of Lemma~\ref{lem:marks}. Fix \(F\) and choose \(U,\psi\) for each \(\epsilon>0\). Divide \eqref{eq:parab-entropy} by \(\ell\) and let \(\rho\downarrow0\). The lower bound for \(\int\psi W\) and the upper bound for \(\int\psi f\log f\) give \((2-\delta)\mu(F)/2\le\delta\mu(F)+d\epsilon\), where \(\delta=d-s\). Letting \(\epsilon\downarrow0\) gives \(s\le d-2/3\). Lemma~\ref{lem:reduce} extends this bound to arbitrary domains.
\end{proof}

\begin{proof}[Proof of Lemma~\ref{lem:parab-entropy}]
Fix an opening \(\alpha>0\) and a point \(p\in\R^d\). Lower the paraboloid with this opening and vertex above \(p\) until it touches the graph of \(v\). The points of contact are precisely the points \((x,v(x))\) for which \(x\) maximises \(v(x)-\alpha|x-p|^2/2\). Such a maximum exists because \(v\) is bounded. The first and second derivative tests give \(p=T_\alpha(x)=x-\nabla v(x)/\alpha\) and \(H(x)\le\alpha I\). Comparing values at \(x\) and \(p\) gives \(v(x)\ge v(p)+g(x)^2/(2\alpha)\), so \(W(x)\le2\alpha\). For \(\lambda=\lambda_{\max}(H)\), define
\(S_\alpha=\{\lambda\le\alpha,\ W/2\le\alpha\}\) and
\[
 E_\alpha=1-\1_{S_\alpha}\det(I-H/\alpha).
\]
For every \(p\) there is at least one maximiser, and every such \(x\) belongs to \(S_\alpha\). Thus \(T_\alpha(S_\alpha)=\R^d\). On \(S_\alpha\), the eigenvalues of \(I-H/\alpha\) are nonnegative and have mean \(1-f/(d\alpha)\le1\). Their product is at most one, so \(0\le E_\alpha\le1\). To estimate its integral, let \(k_R=\sup_{|x|\ge R}g(x)/\alpha\). If \(|x|\ge R\), then \(|T_\alpha(x)|\ge R-k_R\). For large \(R\), every \(p\in B(0,R-k_R)\) therefore has a preimage in \(S_\alpha\cap B(0,R)\). Since \(DT_\alpha=I-H/\alpha\), the area formula \cite[Theorem~2.71 and Remark~2.72]{AFP} gives
\[
 \int_{B(0,R)} E_\alpha\le |B(0,R)|-|B(0,R-k_R)|.
\]
For fixed \(t\), the expansion of the potential at infinity gives
\[
 g(x)=\frac{M}{|\mathbb S^{d-1}|}\,|x|^{1-d}(1+o(1))
 \qquad (|x|\to\infty).
\]
Consequently, the difference between the two volumes tends to \(M/\alpha\). By monotone convergence, \(\int E_\alpha\le M/\alpha\).

For a nonnegative \(\psi\in C_c^\infty(\R^d)\), the weighted area formula gives \(\int\psi\le\int(1-E_\alpha)\psi(T_\alpha)\). Expand \(\psi(T_\alpha)\) to first order at \(x\). The resulting linear term is \(-\alpha^{-1}\int(1-E_\alpha)\nabla\psi\cdot\nabla v\). Integration by parts gives \(-\alpha^{-1}\int\nabla\psi\cdot\nabla v=\alpha^{-1}\int\psi f\). For the term involving \(E_\alpha\), Cauchy--Schwarz gives a bound of \(C_\psi M\alpha^{-3/2}\), since \(\int g^2\le M\) and \(\int E_\alpha^2\le\int E_\alpha\le M/\alpha\). The integrated Taylor remainder is at most \(C_\psi M\alpha^{-2}\). Hence
\begin{equation}\label{eq:parea}
 \int\psi E_\alpha\le \alpha^{-1}\int\psi f+
                  O_{\psi,M}(\alpha^{-3/2}+\alpha^{-2}).
\end{equation}
Let \(L=\max(1,\lambda,W/2)\). For \(1\le\alpha<L\) we have \(E_\alpha=1\), and for \(\alpha\ge L\) we have \(E_\alpha=1-\det(I-H/\alpha)\). Integrate \eqref{eq:parea} over \(1\le\alpha\le T\), subtract \((\log T)\int\psi f\), and let \(T\to\infty\). Splitting the integral in \(\alpha\) at \(L\) gives
\begin{equation}\label{eq:opening}
 \int\psi\left[L-1+\int_L^\infty
 \left(1-\det(I-H/\alpha)-f/\alpha\right)d\alpha\right]
 \le\int\psi f\log L+O(1).
\end{equation}
Here \(t\) is fixed as \(T\to\infty\). On the support of \(\psi\), \(L\) is bounded and the expansion of the determinant gives \(1-\det(I-H/\alpha)-f/\alpha=O(\alpha^{-2})\) uniformly as \(\alpha\to\infty\). The error on the right is bounded independently of \(t\) by \eqref{eq:parea}.

For \(\alpha\ge L\), the eigenvalues of \(I-H/\alpha\) are nonnegative and have mean \(1-f/(d\alpha)\). The arithmetic--geometric mean inequality therefore gives
\[
 \det(I-H/\alpha)\le (1-f/(d\alpha))^d
             \le 1-f/\alpha+C_d(f/\alpha)^2.
\]
Integrating the quadratic term from \(L\) to infinity gives \(C_df^2/L\le dC_df\), since \(f=\tr H\le d\lambda\le dL\). As \(\int f=M\), \eqref{eq:opening} yields \(\int\psi L\le\int\psi f\log L+O(1)\). The assertion is immediate for \(\psi=0\). Otherwise \(M_\psi=\int\psi f>0\). Jensen's inequality for \(\log\), applied to \(L/f\) with respect to the probability measure \(\psi f\,dx/M_\psi\), gives
\begin{equation}\label{eq:openingentropy}
 \int\psi f\log L
 \le \int\psi f\log f+M_\psi\log\frac{\int\psi L}{M_\psi}.
\end{equation}
Let \(Y=\int\psi L\). Since \(f\le C_M\rho^{-d}\) and \(M_\psi\) is bounded, the entropy integral is at most \(C(1+\ell)\). Together with \(-M_\psi\log M_\psi\le 1/e\), the last two inequalities give \(Y\le C(1+\ell)+C\log^+Y\). It follows that \(Y=O(1+\ell)\), so the last term of \eqref{eq:openingentropy} is bounded above by \(O(1+\log(1+\ell))=o(\ell)\). Since \(W/2\le L\), this proves \eqref{eq:parab-entropy}.
\end{proof}

The preceding proof uses only the trace of \(H\) to bound the determinant in \eqref{eq:opening}. Taking the largest eigenvalue into account gives a stronger bound, in particular \(D_3\le25/11\).
\begin{prop}\label{prop:parab}
Let \(m=d-1\) and \(0<u<1\), and define
\[
 A=(1+u/m)^m,\qquad C=\frac{m+1}{m}(A-1),\qquad \theta=(1-u)A .
\]
Then \(D_d\le d-(C+\theta)/(1+C+\theta/2)\). In particular
\(D_3\le25/11\).
\end{prop}
\begin{proof}
For \(\alpha\ge L\), separate the factor \(1-\lambda/\alpha\) in the determinant. The arithmetic--geometric mean inequality for the remaining \(m\) eigenvalues of \(I-H/\alpha\) gives
\[
 \det(I-H/\alpha)\le(1-\lambda/\alpha)
                   (1+(\lambda-f)/(m\alpha))^m .
\]
Compare the right-hand side with \(J(\lambda/\alpha)\), where \(J(z)=(1-z)(1+z/m)^m\). As polynomials in \(\alpha^{-1}\), both have constant term one. Their linear terms are \(-f/\alpha\) and zero, respectively. For \(2\le j\le d\), the coefficients of \(\alpha^{-j}\) differ by \(O_d(f\lambda^{j-1})\), since \(0\le f\le d\lambda\). As \(L\ge\lambda\) and \(\int_L^\infty\alpha^{-j}\,d\alpha=L^{1-j}/(j-1)\), these terms together contribute a pointwise error of \(O_d(f)\) to \eqref{eq:opening}.

The function \(L+\int_L^\infty[1-J(\lambda/\alpha)]\,d\alpha\) is convex in \(L\ge\lambda\), with derivative \(J(\lambda/L)\). Its tangent at \(L=\lambda/u\) is \(C\lambda+\theta L\), since \(\int_0^u[-J'(z)]\,dz/z=C\). The inequality extends to \(\lambda=0\) by continuity. Equations~\eqref{eq:opening} and~\eqref{eq:openingentropy} now give
\[
 \int\psi(C\lambda+\theta L)\le\int\psi f\log f+o(\ell).
\]
Choose \(F,U,\psi\) as in the proof of Theorem~\ref{th:uniform}. Divide by \(\ell\), let \(\rho\downarrow0\) and then let \(\epsilon\downarrow0\). Since \(\lambda\ge H_{nn}\) and \(L\ge W/2\), the local estimates give
\(C(1-\delta)+\theta(2-\delta)/2\le\delta\). Solving for \(\delta=d-s\) and applying Lemma~\ref{lem:reduce} gives the stated bound. When \(d=3\) and \(u=1/2\), we have \(C=27/32\) and \(\theta=25/32\), so \(\delta\ge8/11\).
\end{proof}

\section{Estimates on self-similar sets}\label{sec:trim}
We compare the restriction of \(\mu_K\) to each cylinder with the image of \(\mu_K\) under the corresponding similarity. The estimate is uniform over the cylinders and will also be used to prove Theorem~\ref{th:approx} in Section~\ref{sec:period}. For the dimension bound we use the exact dimensionality given by that theorem to estimate the integral of the second derivative in the direction normal to the level surface. We also obtain balls tangent to the sublevel sets of \(v\).

Let \(K\) be a compact nonpolar self-similar set satisfying \eqref{eq:separation}. Rescale its parent ball to \(B=B(0,1)\), so \(K\subset B/2\), and let \(\mu=\mu_K\) be its normalised equilibrium measure. Thus
\[
 v_0=I(\mu)-\Phi*\mu,\qquad v=P_{\rho^2}v_0,\qquad f=P_{\rho^2}\mu.
\]
Relative to Section~\ref{sec:entropy}, this divides \(v_0,v,f,g,H\) and \(W\) by \(\capn K\). In particular \(\int f=1\).

\subsection{Harmonic measure on cylinders}\label{subsec:prefix}
Carleson's estimate on nested planar annuli \cite[Lemma~5]{Carleson} and Makarov's comparison of cylinder masses \cite[\S5, proof of (5.3)]{Makarov} give related estimates in the plane. Here the error is uniform over all words and tends to zero as the separation increases.

For a word \(w\), let \(S_w\) be the composed homothety, \(R_w\) its contraction ratio, and \(p_w=\mu(S_wK)\) the mass of the cylinder. The empty word has \(S_w\) equal to the identity and \(R_w=p_w=1\).

\begin{lemma}\label{lem:prefix}
Suppose the closed balls \(S_i(L\bar B)\) are pairwise disjoint and contained in \(B\), where \(L\) is sufficiently large in terms of \(d\). There is an \(\epsilon_L=O_d(L^{-1/3}+L^{-q/3})<1\) such that, for every word \(w\), \(p_w>0\) and for every Borel \(A\subset K\),
\begin{equation}\label{eq:prefix}
 (1-\epsilon_L)\mu(A)
 \le\frac{\mu(S_w A)}{p_w}
 \le(1+\epsilon_L)\mu(A).
\end{equation}
In particular there is a constant \(p_*>0\) depending on \(K\) such that \(p_{wi}/p_w\ge p_*\) for every \(w,i\).
\end{lemma}
\begin{proof}
Fix a nonempty word \(w\). The balls \(S_u(L\bar B)\) for words \(u\) of the same length are pairwise disjoint and contained in \(B\). Indeed, at the first differing digit the two balls lie in disjoint enlarged child balls, since every subsequent image of \(L\bar B\) lies in \(B\). Thus \(S_w(LB)\) meets no other cylinder at this depth.

In coordinates given by \(S_w^{-1}\), take the two radii \(R_{\rm in}=L^{1/3}\) and \(R_{\rm out}=L^{2/3}\). For \(A\subset K\) Borel and \(|x|=R_{\rm in}\), the probability that unrestricted Brownian motion from \(x\) first hits \(K\) in \(A\) is
\[
  (1+O_d(R_{\rm in}^{-1}))\,c_d R_{\rm in}^{-q}e_K(A).
\]
Apply the Kelvin transform to the hitting probability outside \(B\). The transform has a removable singularity at zero because the total hitting probability is \(O(|x|^{-q})\). The mean-value property and the spherical average of the hitting probability give \(c_de_K(A)\) as the value of the Kelvin transform at the origin. The interior gradient bound for a positive harmonic function gives the relative error uniformly in \(A\), and if \(e_K(A)=0\) the hitting probability vanishes. Killing at the outer sphere removes at most \(C_d R_{\rm out}^{-q} e_K(A)\), by the same estimate and the strong Markov property. The probability of first hitting \(K\) in \(A\) before reaching the outer sphere is \(c_dR_{\rm in}^{-q}e_K(A)\) up to a relative error \(O_d(R_{\rm in}^{-1}+(R_{\rm in}/R_{\rm out})^q)\). The outer sphere encloses only the chosen cylinder at this generation.

Start Brownian motion uniformly on a sphere enclosing \(B\). Its hitting distribution on \(K\) is a positive constant times \(e_K\). With positive probability the path enters the inner sphere of the chosen cylinder before hitting another cylinder. Indeed, it can follow a tube from the enclosing sphere to the inner ball while avoiding the other finitely many disjoint cylinder balls at that depth. The Brownian path started on the inner sphere in \(S_w^{-1}\) coordinates has positive probability of hitting \(K\) before the outer sphere because \(\capn K>0\). Thus \(p_w>0\).

Count an entrance each time the path hits the inner sphere after visiting the outer sphere, including its first entrance. Let \(N\) be the number of such entrances before the path first hits \(K\) in the original coordinates. After each entrance the conditional probability of hitting \(S_wK\) before the next visit to the outer sphere has a positive lower bound depending only on \(K\) and \(L\). Thus \(\E N<\infty\). Every first hit in \(S_w A\) occurs between one of these entrances and the following visit to the outer sphere. By the strong Markov property, the bounds for a single entrance, multiplied by \(\E N\), bound the probability of a first hit in \(S_w A\). Dividing by the corresponding bounds for \(A=K\) cancels \(\E N\). The distribution of the hitting point from the enclosing sphere identifies this ratio with \(\mu(S_w A)/p_w\), proving \eqref{eq:prefix}. For the empty word the ratio equals \(\mu(A)\). Taking \(A=S_iK\) gives the final claim with \(p_*=(1-\epsilon_L)\min_i p_i>0\).
\end{proof}

\subsection{Dimension and tangent balls}
For the remainder of this section let \(K\) be one of the sets of Theorem~\ref{th:approx}, with \(L\) as in Lemma~\ref{lem:prefix}. Suppose its normalised equilibrium measure has dimension \(s>d-1\). Constants below may depend on \(K\). Fix a smooth compactly supported cutoff \(0\le\psi\le1\) equal to one on a sufficiently large ball about \(K\).

\begin{lemma}\label{lem:heatdim}
At heat time \(\rho^2\), with \(\ell=\log(1/\rho)\), one has
\[
 \lim_{\rho\downarrow0}\frac1\ell\int\psi W=s-q,\qquad
 \liminf_{\rho\downarrow0}\frac1\ell\int\psi H_{nn}\ge s-q-1.
\]
\end{lemma}
\begin{proof}
For each \(s'\in(d-1,s)\), exact dimensionality gives the upper bound on the measure of balls with exponent \(s'\) at \(\mu\)-almost every \(y\). Applying the translated heat kernel estimates in the proof of Lemma~\ref{lem:marks} at those points and letting \(s'\uparrow s\) gives the two lower bounds. The normalisation \(v\le I(\mu)\) permits \(-\log v\) to be negative, but its negative part is bounded uniformly in \(\rho\) and vanishes after division by \(\ell\). To bound \(\int\psi W\) from above, integrate \(\partial_b P_bv_0=P_b\mu\) over \([\rho^2/2,\rho^2]\) and use \(P_{\rho^2/2}v_0\ge0\). Restricting the convolution to \(B(y,\rho)\) gives
\[
 v(y+\sqrt2\rho z)\ge c\rho^{-q}\exp[-C(1+|z|)^2]\mu(B(y,\rho)).
\]
For \(y\in K\), the first cylinder containing \(y\) with diameter at most \(\rho/2\) is contained in \(B(y,\rho)\). Its depth is at most \(C(1+\ell)\) because the largest contraction ratio is less than one, and its mass is at least \(p_*^{C(1+\ell)}\). Thus the displayed lower bound gives an integrable upper bound \(C(1+|z|^2)\) for \(-\log v(y+\sqrt2\rho z)/\ell\) when \(\ell\ge1\). Exact dimensionality improves the pointwise upper limit to \(s-q\) for \(\mu\)-almost every \(y\). Since \(\psi=1\) near \(K\), the reverse Fatou inequality applied to the Gaussian representation of \(-\int\psi f\log v\) gives \(\limsup\ell^{-1}\int\psi W\le s-q\).
\end{proof}

Let \(h=(H_{nn}-f)/W\) at noncritical points and \(h=0\) elsewhere. Define a probability measure \(\gamma_\rho\) and a number \(\xi\) by
\[
 d\gamma_\rho=\frac{\psi W\,dx}{\int\psi W},\qquad
 \xi=\frac{s-d+1}{s-d+2}.
\]
Since \(Wh=H_{nn}-f\) almost everywhere and \(0\le\int\psi f\le1\), Lemma~\ref{lem:heatdim} gives
\begin{equation}\label{eq:mean-curvature}
 \liminf_{\rho\downarrow0}\int h\,d\gamma_\rho
 \ge \frac{s-q-1}{s-q}=\xi .
\end{equation}
To bound this mean with expanding balls, we need points of contact whose radii remain positive in the coordinate \(r|\nabla v|/v\). The next lemma finds such points on each scale and bounds the contribution from those discarded.

Let \(A=B\setminus\bigcup_i S_i\bar B\), the part of the parent ball outside its closed child balls. Stop each infinite word at its first prefix \(w\) with \(R_w\le\rho\). Up to null boundaries, \(B\) is the union of the stopped balls \(S_w B\) and the regions \(S_w A\) belonging to their strict ancestors. In the coordinates \(x=S_wy\) of each ball, set
\[
 U_w(y)=\frac{R_w^q}{p_w}v_0(S_wy),\qquad
 u_{w,\eta}=P_\eta U_w,\qquad \eta=\rho^2/R_w^2.
\]
Indeed \(v(S_wy)=p_wR_w^{-q}u_{w,\eta}(y)\), so \(H(S_wy)\) and \(W(S_wy)\) are \(p_w R_w^{-d}\) times \(D^2u_{w,\eta}(y)\) and \(|\nabla u_{w,\eta}(y)|^2/u_{w,\eta}(y)\), respectively. Integration in \(x\) leaves the single factor \(p_w\).

\begin{lemma}\label{lem:trim}
For \(\beta>0\), let \(\mathcal G_\beta\) be the union, over all strict ancestors \(w\) of stopped words, of the sets
\[
 S_w\{y\in A:|\nabla u_{w,\eta}(y)|\ge\beta\}.
\]
Thus \(\mathcal G_\beta\) depends on the smoothing length \(\rho\). With \(|H|\) denoting the operator norm of the Hessian,
\[
 \lim_{\beta\downarrow0}\limsup_{\rho\downarrow0}
 \frac1{\ell}\int_{\mathcal G_\beta^c}\psi(W+|H|)=0 .
\]
On \(\mathcal G_\beta\) one has \(|H|/W\le C_\beta\). If \(x\in \mathcal G_\beta\cap S_wA\), then \(R_wg(x)/v(x)\ge c_\beta>0\), and there is a ball of radius \(\kappa_\beta R_w\) internally tangent at \(x\) to \(\{v\le v(x)\}\), with \(0<\kappa_\beta\le1\).
\end{lemma}
\begin{proof}
Let \(\mu_w=(S_w^{-1})_*(\mu|_{S_wK})/p_w\) be the conditional measure on the cylinder, rescaled to \(K\). Separation ensures that \(S_w(2B)\) meets no other cylinder of the same generation. Hence \(\Delta U_w=\mu_w\) in \(2B\), and \(U_w+\Phi*\mu_w\) is a positive harmonic function there. Its integral against \(\mu\) is \(I(\mu)\). Indeed \(U_w=0\) quasi-everywhere on \(K\), and by symmetry of the kernel \(\int\Phi*\mu_w\,d\mu=\int\Phi*\mu\,d\mu_w=I(\mu)\). Both measures have finite energy. Since \(\mu\) is a probability supported in \(B/2\), Harnack's inequality gives a uniform upper bound for this harmonic function, and hence for \(U_w\), on \(3B/2\).

We also need a bound \(U_w(y)\le C(1+|y|)^C\) independent of \(w\). Pass to parent coordinates until the image of \(y\) lies in \(3B/2\) or the root is reached. After \(k\) steps the coordinate map has translation in \(B\) and contraction at most \(r_{\max}^k\), where \(r_{\max}=\max_i r_i<1\). Hence \(O(1+\log(1+|y|))\) steps suffice. Each step contributes at most a factor of \(p_*^{-1}\) in the normalisation of \(U_w\), and at the root \(v_0\le I(\mu)\) everywhere.

The compact set \(\bar A\) has a neighbourhood compactly contained in \(3B/2\setminus K\). On a slightly smaller neighbourhood the functions \(u_{w,\eta}\), \(0<\eta\le1\), are precompact in \(C^2\). When \(\eta\) stays away from zero, this follows by differentiating the Gaussian and using the common polynomial bound. When \(\eta\to0\), apply interior estimates to \(U_w\), which is harmonic off \(K\) in \(2B\), and use Gaussian decay for the contribution from outside the larger neighbourhood.

At limiting heat time zero a diagonal subsequence converges to a nonnegative harmonic limit on \(3B/2\setminus K\). This set is connected. At sufficiently fine depth, any two prescribed points lie outside the disjoint cylinder balls and can be joined by a path avoiding those balls. The limit has outward flux one through \(\partial B\), since \(\Delta U_w=\mu_w\) in \(2B\) and \(\mu_w(K)=1\). It is therefore nonconstant and strictly positive. For positive limiting heat times one can use the charge directly. On all of \(\R^d\), \(\Delta U_w\) is the pullback of the positive charge divided by \(p_w\), so \(\Delta U_w\ge\mu_w\). Since \(U_w\ge0\), the heat equation gives
\[
 u_{w,\eta}\ge \int_{\eta/2}^{\eta}P_b\mu_w\,db,\qquad
 \Delta u_{w,\eta}\ge P_{\eta}\mu_w .
\]
On each fixed compact set both right sides are bounded below by positive constants uniform in \(w\) and \(\eta\) in any compact subinterval of \((0,\infty)\), since \(\mu_w\) is a probability on \(K\). Thus every positive-time limit is strictly positive and nonconstant. It is also real analytic. Along a subsequence the nonnegative \(U_w\) converge weakly on compact sets by their common polynomial bound, and the limit is the convolution of their weak limit with a Gaussian. Together with the zero-time result this bounds the functions \(u_{w,\eta}\) away from zero on \(\bar A\). The critical set of every limit has zero volume.

Consequently, the integrals of \(|D^2u|+|\nabla u|^2/u\) over \(\bar A\cap\{|\nabla u|<\beta\}\) tend to zero uniformly in \(w,\eta\) as \(\beta\downarrow0\). Indeed, along any \(C^2\)-convergent subsequence, the indicators tend to zero outside the critical set of the limit, and the integrands are uniformly bounded. After the change of variables \(x=S_wy\), the contribution from each ancestor is \(p_w\) times the integral over the corresponding subset of \(A\). The sum of the \(p_w\) at a given depth is at most one, and the maximum depth is \(O(1+\ell)\). On the stopped balls \(1\le\eta\le r_{\min}^{-2}\), where \(r_{\min}=\min_i r_i\). The same positive-time bounds apply on all of \(\bar B\), and the stopped weights sum to one. On \(\supp\psi\setminus B\) the function \(v_0\) is strictly positive and harmonic in a neighbourhood, so \(v\to v_0\) there in \(C^2\) and the contribution is \(O(1)\). If \(\omega(\beta)\) is the uniform bound for the integrals over \(\bar A\cap\{|\nabla u|<\beta\}\), then \(\omega(\beta)\to0\) and
\[
 \int_{\mathcal G_\beta^c}\psi(W+|H|)
       \le C(1+\ell)\omega(\beta)+O(1).
\]
Taking first \(\rho\downarrow0\) after division by \(\ell\), then \(\beta\downarrow0\), proves the asserted limit.

On \(\mathcal G_\beta\), the uniform \(C^2\) bounds and \(|\nabla u_{w,\eta}|\ge\beta\) give both ratio estimates. For the tangent ball, take reference coordinates \(y=S_w^{-1}x\) and let \(n\) be the unit gradient direction there. For \(y'\in\bar B(y-\kappa n,\kappa)\), one has \(n\cdot(y'-y)\le-|y'-y|^2/(2\kappa)\). Choose \(\kappa=\kappa_\beta>0\) so that this ball stays in the common neighbourhood of \(\bar A\) and the negative linear term in Taylor's formula dominates the quadratic remainder. Then \(u_{w,\eta}(y')\le u_{w,\eta}(y)\) throughout the ball. Applying \(S_w\) gives the claimed radius.
\end{proof}

\section{Maxima on expanding balls}\label{sec:ball}
For \(K\) as in Section~\ref{sec:trim}, the dimension of \(\mu_K\) gives the lower bound in \eqref{eq:mean-curvature} for \(\liminf_{\rho\downarrow0}\int h\,d\gamma_\rho\). To bound that dimension from above, we use maxima of \(v\) on expanding balls to control weighted averages of functions of \(h\). At a maximising point \(x\) on a ball of radius \(r\), the centre is \(x-rn(x)\). Let \(z=rg(x)/v(x)\) and \(m=d-1\). The tangential block of \(H/W\) has trace \(-h\). Replacing its \(m\) eigenvalues by their mean gives the comparison determinant \(C_m(z)=(1+hz/m)^m\).

Let \(G\) be a nonnegative Lipschitz, piecewise \(C^1\) function on \([0,2]\) such that \(zG(z)\) is nondecreasing. Continue \(G\) by \(2G(2)/z\) for \(z>2\). Call an endpoint \(t\) admissible for \(h\) if \(0<t\le2\) and \(ht\ge-m\). Define
\begin{align}
 R_m^G(h,t)
 &= C_m(t)(1/t+h-1)G(t) \notag\\
 &\quad + h\bigl(1-(1-1/m)h\bigr)
          \int_0^t(1+hz/m)^{m-1}G(z)\,dz .
 \label{eq:scalar-endpoint}
\end{align}
In the proof, contact may cease at different radii at different points. A lower bound for \eqref{eq:scalar-endpoint} must therefore hold for every admissible endpoint. We also cut off the weight \(G\) near zero to eliminate the lower endpoint term in the radius integration. For \(0<\epsilon<1\), let \(\chi_\epsilon\) vanish on \([0,\epsilon]\), increase linearly to one on \([\epsilon,2\epsilon]\), and equal one thereafter. For a fixed weight \(G\), let \(G_\epsilon=G\chi_\epsilon\), \(R_m=R_m^G\) and \(R_{m,\epsilon}=R_m^{G_\epsilon}\).

\begin{prop}\label{prop:ball}
Suppose \(B_0\) is Borel measurable, \(|B_0(h)|\le C(1+|h|)\), and for every admissible pair \((h,t)\),
\begin{equation}\label{eq:assumball}
 R_m(h,t)\ge B_0(h),\qquad R_{m,\epsilon}(h,t)\ge-C(1+|h|)
\end{equation}
for all sufficiently small \(\epsilon\), uniformly in \((h,t)\). Then
\[
 \limsup_{\rho\downarrow0}\frac{1}{\log(1/\rho)}
                  \int\psi W B_0(h)\le0 .
\]
\end{prop}
\begin{proof}
\emph{Contacts and their Jacobian.}
Fix the smoothing length \(\rho\). For a centre \(y\) and radius \(r>0\), set \(Q(r,y)=\max_{\bar B(y,r)}v\). Strict subharmonicity places each maximiser \(x\) on the sphere. The Hopf boundary lemma gives a positive outward normal derivative there, so \(g(x)>0\) and \(y=x-rn(x)\).

Conversely, at a noncritical point \(x\) the balls \(\bar B(x-rn(x),r)\) are nested. For all sufficiently small \(r>0\), Taylor's formula shows that \(x\) maximises \(v\) on the ball, as in the last step of Lemma~\ref{lem:trim}. The contact radii thus form an interval with right endpoint \(r_*(x)\), possibly infinite. This endpoint is measurable by continuity of \(Q\) and \(n\) on their respective domains.

At fixed \(r\), \(Q\) is locally Lipschitz in \(y\). At points of differentiability each maximising function \(v(y+r\omega)\) touches \(Q(r,\cdot)\) from below and hence has gradient \(\nabla_y Q\). This nonzero gradient determines the unique maximiser \(x=y+r\nabla_y Q/|\nabla_y Q|\). In an orthonormal frame with first vector \(n(x)\), the matrix \(H/W\) has the block decomposition
\[
 \frac{H}{W}=\begin{pmatrix} h_0 & u^T\\ u&T\end{pmatrix},
 \qquad
 \begin{aligned}
 J(z)&=\det(I-zT),\\
 M(z)&=h_0 J(z)+z u^T\cof(I-zT)u .
 \end{aligned}
\]
Here \(T\) is the tangential block and \(\cof\) denotes the cofactor matrix. The second derivative test on the sphere gives \(I-zT\succeq0\). Since \(Dn=(I-nn^T)H/g\), the Jacobian of \(x\mapsto x-rn(x)\) is \(J(z)\).

At a unique contact with \(J(z)>0\), the implicit function theorem gives a smooth branch of maximisers. Indeed, all nearby maximisers converge to \(x\) and satisfy the same contact equation. At fixed centre \(y\), that equation gives \(x_r=(I-rDn)^{-1}n\). In the normal frame this vector has components \(1\) and \(z(I-zT)^{-1}u\). Since \(\nabla g=Hn\), we obtain
\[
 Q_r=g(x),\qquad J(z)\,\partial_r[g(x)]=W M(z).
\]
These identities hold at almost every \((r,y)\). For fixed \(r\) the area formula, applied on a countable exhaustion of \(\{g>0\}\), sends singular contacts to a null set of centres. For fixed \(x\), every contact with \(0<r<r_*(x)\) is unique and nonsingular. Indeed, take a larger contact ball at \(x\). Every other point of the smaller ball lies in the interior of the larger one, where strict subharmonicity gives \(v<v(x)\). The second derivative test at the larger radius gives \(I-zT\succ0\) at the smaller radius. By Fubini's theorem, the graph of the finite endpoints \(r=r_*(x)\) has product measure zero. Its image under \((r,x)\mapsto(r,x-rn(x))\) also has measure zero, since this map is locally Lipschitz on \(\{g>0\}\). Thus the change of variables on the interior contacts has multiplicity one, with Jacobian \(J(z)\).

\smallskip\noindent\emph{Integration with respect to the radius.}
Let \(\Gamma_\epsilon(z)=zG_\epsilon(z)\) and let \(Q_r^+\) denote the right derivative with respect to \(r\), where \(0<r\le1\). We integrate the derivative of
\[
 F_\epsilon(r,y)=\frac{Q_r^+}{r}G_\epsilon\left(\frac{rQ_r^+}{Q}\right)
                =\frac{Q}{r^2}\Gamma_\epsilon\left(\frac{rQ_r^+}{Q}\right).
\]
At fixed \(y\), \(Q\) is locally semiconvex in \(r\), since the functions \(r\mapsto v(y+r\omega)\) have a common lower bound on their second derivatives on compact sets. On a compact interval of positive radii this gives \(Q_r^+(r_2,y)-Q_r^+(r_1,y)\ge-C(r_2-r_1)\) for \(r_1<r_2\). Multiplication by the positive Lipschitz factor \(r/Q\) preserves such a lower increment bound, as \(Q_r^+\) is bounded there. Applying the nondecreasing Lipschitz function \(\Gamma_\epsilon\), then multiplying by \(Q/r^2\), gives \(F_\epsilon(r_2,y)-F_\epsilon(r_1,y)\ge-C'(r_2-r_1)\). Hence \(F_\epsilon+C'r\) is nondecreasing. In particular the jump and Cantor parts of its distributional derivative, and of \(\partial_rF_\epsilon\), are nonnegative \cite[\S3.2]{AFP}. These local constants may depend on \(\rho,\epsilon\). The set where the weight is not differentiable has zero product measure in \((r,x)\), since \(z=rg/v\) is strictly increasing in \(r\) at fixed \(x\).

At fixed \(\rho,\epsilon\), \(F_\epsilon\) vanishes for sufficiently small \(r\), uniformly for \(y\in\supp\psi\). Also \(F_\epsilon\le 2G(2)\sup v/r^2\), because \(zG_\epsilon(z)\le2G(2)\). On compact subintervals of \(r>0\), the common semiconvexity and the bounds on \(Q,Q_r^+\) give uniform local bounds on the variation for \(y\in\supp\psi\) at fixed \(\rho\). Integrating the absolutely continuous part of the derivative and using the upper endpoint bound gives
\begin{equation}\label{eq:ebudget}
 \int\psi(y)\int_0^1 (\partial_rF_\epsilon)_{\rm ac}(r,y)\,dr\,dy\le C_K ,
\end{equation}
where \(G\) and \(\psi\) are fixed and the bound is independent of \(\rho,\epsilon\).

Along a smooth branch \(Q_r=g\), so the argument \(z=r g/Q\) of the weight satisfies \(\partial_r z=g/Q+r\,\partial_r g/Q-rg^2/Q^2\) at fixed \(y\). Differentiate \(F_\epsilon\) there, multiply by \(J\) to pass from \(y\) to \(x\), and use \(J\partial_r g=WM\). Now \(dr=(v/g)\,dz\) at fixed \(x\). After division by \(W\) the integrand is
\begin{equation}\label{eq:j}
 j=-\frac{JG_\epsilon}{z^2}+\frac{MG_\epsilon}{z}
             +G_\epsilon'(J/z+M-J).
\end{equation}
For \(z>2\) it equals \(2G(2)J(z)(z-2)/z^3\ge0\). We may truncate the integral at \(X=\min(2,r_*g/v,g/v)\), where the last entry comes from \(r\le1\).

Choose the transition region of \(\psi\) sufficiently far from \(K\). Within distance two of this region \(v\) and \(g\) are bounded above and away from zero, and \(H\) is bounded, uniformly for small \(\rho\). These bounds follow from \(C^2\) convergence to the exterior harmonic potential and the leading term of its expansion at infinity. The cutoffs \(\psi(x-rn)\) and \(\psi(x)\) agree outside this neighbourhood, and \(j\) vanishes for \(z\le\epsilon\) up to endpoints. Replacing the first cutoff by the second therefore introduces an error of \(O_{K,\epsilon}(1)\), giving
\begin{equation}\label{eq:source}
 \int\psi W\int_0^X j(z)\,dz\le O_{K,\epsilon}(1).
\end{equation}

\smallskip\noindent\emph{Comparison with the scalar determinant.}
The coefficient of \(M\) in \eqref{eq:j} is \((zG_\epsilon)'/z\ge0\). Since \(I-zT\succeq0\) and \(f\ge0\), we may discard the mixed term in \(M\) and replace \(h_0\) by \(h=h_0-f/W=-\tr T\). This bounds \(j\) below by the expression with \(M=hJ\). The scalar factor multiplying \(J\) can have either sign. To compare the integrals in both cases we use monotonicity of the determinant ratio, which lets us average over shorter intervals.

On \(0<z<X\) all eigenvalues \(\lambda_i\) of \(T\) satisfy \(\lambda_i<1/z\), since contact persists to larger radii. Convexity of \(\lambda\mapsto\lambda/(1-z\lambda)\) gives
\[
 (\log J)'=-\sum_{i=1}^m\frac{\lambda_i}{1-z\lambda_i}
                  \le \frac{h}{1+hz/m}=(\log C_m)' .
\]
Consequently \(U(z)=J(z)/C_m(z)\) decreases from one on this interval. Regard \(U(z)\) as the probability that a random endpoint \(t\) exceeds \(z\), with the residual mass at \(X\). Every such \((h,t)\) is admissible, since \(I-tT\succeq0\) implies \(m+ht\ge0\), including at \(t=X\).

By Fubini's theorem, the integral with \(M=hJ\) is an average of integrals with \(J\) replaced by \(C_m\) and upper limit \(t\). Integrating the \(G_\epsilon'\) term by parts gives no lower endpoint term, since \(G_\epsilon\) vanishes near zero. For \(L=G_\epsilon\) this gives
\begin{align}
 R_m^L(h,t)
 &= C_m(t)(1/t+h-1)L(t) \notag\\
 &\quad+\int_0^t L(z)
 \left[\frac{h C_m(z)-C_m'(z)}z+(1-h)C_m'(z)\right]dz .
 \label{eq:axial}
\end{align}
Indeed, substitution of \(C_m(z)=(1+hz/m)^m\) reduces the bracket to the integrand factor in \eqref{eq:scalar-endpoint}, including its continuous value at zero. Thus \eqref{eq:axial} also represents the untruncated functional for \(L=G\). For the endpoint law at \(x\) we have proved
\[
 \int_0^X j(z)\,dz\ \ge\ \E R_{m,\epsilon}(h,t).
\]

\smallskip\noindent\emph{Removal of the cutoff.}
Fix the gradient threshold \(\beta>0\) of Lemma~\ref{lem:trim}. On \(\mathcal G_\beta\), the tangent ball and the lower bound on \(R_wg/v\) imply \(X\ge c_\beta'>0\), while \(|h|\) and \(|T|\) are bounded. The determinants \(J,C_m\) have the same linear coefficient \(h\) at zero. Thus \(1-U(\zeta)\le C_\beta\zeta^2\) for all sufficiently small \(\zeta<c_\beta'\), uniformly on \(\mathcal G_\beta\).

For \(t\ge\zeta\) and \(2\epsilon<\zeta\), the endpoint term of \eqref{eq:scalar-endpoint} is unchanged by the cutoff. The integral changes by at most \(C_\beta\epsilon\) since \(G\) and \(G_\epsilon\) differ only on \([0,2\epsilon]\), where its kernel is uniformly bounded. For \(t<\zeta\), the second inequality in \eqref{eq:assumball} bounds the loss, and the endpoint law assigns this event mass at most \(1-U(\zeta)\). Given \(\gamma>0\), choose first \(\zeta\) and then \(\epsilon\) so that \(\E R_{m,\epsilon}(h,t)\ge B_0(h)-\gamma\) on \(\mathcal G_\beta\). On the complement, \eqref{eq:assumball} and \(W|h|\le C_d|H|\) bound the loss after multiplication by \(W\) by \(C(W+|H|)\), independently of \(\beta,\epsilon\). Thus \eqref{eq:source} gives
\[
 \int\psi WB_0(h)\le O_{K,\epsilon}(1)+\gamma\int\psi W
       +C\int_{\mathcal G_\beta^c}\psi(W+|H|).
\]
With \(\beta,\gamma,\epsilon\) fixed, divide by \(\ell=\log(1/\rho)\) and let \(\rho\downarrow0\). Lemmas~\ref{lem:heatdim} and~\ref{lem:trim}, followed by \(\gamma\downarrow0\) and \(\beta\downarrow0\), give the result.
\end{proof}

\section{Bounds from the scalar inequalities}\label{sec:scalar}
By Lemma~\ref{lem:heatdim}, \(\int\psi W/\log(1/\rho)\to s-d+2>0\). Proposition~\ref{prop:ball} therefore gives \(\limsup_{\rho\downarrow0}\int B_0(h)\,d\gamma_\rho\le0\) for every admissible minorant \(B_0\). If \(B_0\) is convex and nondecreasing, Jensen's inequality and the lower bound on \(\int h\,d\gamma_\rho\) in \eqref{eq:mean-curvature} give
\begin{equation}\label{eq:dimension-test}
 B_0(\xi)\le0 .
\end{equation}

\subsection{An exponential weight}
Choose \(G(z)=a+e^{-z}\) on \([0,2]\), so that \(G''+G'=0\) cancels an interior term in the calculation below. For \(\Gamma(z)=zG(z)\) to join its constant continuation with zero derivative at \(2\), we must take \(a=e^{-2}\). Then \(\Gamma'(z)=a+(1-z)e^{-z}\ge0\) on \([0,2]\). Let \(c=1+a\).

Let \(A(z)=\Gamma'(z)/z\) for \(z>0\). In \eqref{eq:axial} set \(L=G\) and consider both \(C_*=C_m\) and \(C_*(z)=e^{hz}\). The latter satisfies \(C_*'=hC_*\) and will serve as the comparison for the cutoff estimate. Let \(R_*(h,t)\) denote the expression with \(C_*\) in place of \(C_m\). Then
\begin{equation}\label{eq:exp}
 R_*(h,t)=ch-a+C_*(t)A(t)+
                    \int_0^t(hC_*-C_*')A(z)\,dz .
\end{equation}
Both sides have the same derivative in \(t\) by \(G''+G'=0\). To determine the integration constant, subtract \(C_*(t)A(t)\) before letting \(t\downarrow0\). Since \(A=G/z+G'\), \(C_*(0)=1\) and \(C_*'(0)=h\), the resulting limit on the left is \((h-1)G(0)-G'(0)=ch-a\). The identity extends to an endpoint with \(1+ht/m=0\) by continuity.

For \(C_*=C_m\) the last term of \eqref{eq:exp} is
\[
 \frac{h^2}{m}\int_0^t(1+hz/m)^{m-1}\Gamma'(z)\,dz\ge0 .
\]
The endpoint term \(C_m(t)A(t)\) is also nonnegative. For \(h\ge0\) and \(t\ge1\), the integral term is at least \(2ah^2/m\) because \(\Gamma(1)\ge2a\). For \(h\ge0\) and \(t\le1\), the endpoint and integral terms together are at least \(a/t+(2a/m)h^2t\), since \(\Gamma'(t)\ge a\) and \(\Gamma(t)\ge2at\). By the arithmetic--geometric mean inequality their sum is then at least \(2ah\sqrt{2/m}\). These estimates give, for every admissible endpoint,
\begin{equation}\label{eq:expbound}
       R_m(h,t)\ge B_0(h):=ch-a+\frac{2a}{m}\frac{h_+^2}{1+h_+},\qquad h_+=\max(h,0).
\end{equation}

It remains to bound \(R_{m,\epsilon}\) uniformly in \(\epsilon\). The ratio \(C_m(z)/e^{hz}\) decreases from one on the admissible interval, since its logarithmic derivative is \(-h^2z/(m+hz)\) in the interior. We can therefore apply the averaging argument of Proposition~\ref{prop:ball} to \(C_m(z)/e^{hz}\) in place of \(J(z)/C_m(z)\). For an endpoint \(t\), the expression with \(e^{hz}\) and \(G_\epsilon\) equals
\[
 e^{ht}(1/t+h-1)G_\epsilon(t)
             +h(1-h)\int_0^te^{hz}G_\epsilon(z)\,dz .
\]
When \(h\notin(0,1)\), the integral coefficient is nonpositive and \(\chi_\epsilon(z)\le\chi_\epsilon(t)\) for \(z\le t\). The displayed expression is therefore at least \(\chi_\epsilon(t)R_*(h,t)\ge-C(1+|h|)\) by \eqref{eq:exp} with \(C_*=e^{hz}\). For \(0\le h\le1\) the integral is nonnegative and the endpoint term is bounded below. Averaging proves the cutoff estimate in \eqref{eq:assumball}.

The minorant in \eqref{eq:expbound} is convex and increasing. Thus \eqref{eq:dimension-test} gives
\begin{equation}\label{eq:dimension-ratio}
 (1+a)\xi-a+\frac{2a}{m}\frac{\xi^2}{1+\xi}\le0 .
\end{equation}
For \(m\ge3\) this gives \(\xi\le t_m\), the positive root in Theorem~\ref{th:main}. At \(\xi=a/(1+a)\) the left side is strictly positive in every finite dimension. Consequently
\[
 s\le d-2+\frac1{1-t_m}<d-1+a .
\]
These bounds are uniform in the set \(K\), so Theorem~\ref{th:approx} gives the higher-dimensional assertion.

\subsection{The three-dimensional bound}
Take \(m=2\), \(\tau=99/500\), and \(G(z)=\min(1,\tau/z)\) for \(z>0\), with \(G(0)=1\). The change of variable \(p=ht\) gives \(p\ge-2\). For either \(L=G\) or \(L=G_\epsilon\) set \(g_0=L(t)\) and \(J_i=\int_0^1 w^iL(tw)\,dw\) for \(i=0,1\). Formula~\eqref{eq:scalar-endpoint} becomes
\begin{equation}\label{eq:pol}
 tR_2^L(h,t)=(1+p/2)^2(1-t+p)g_0+
                   \tfrac12p(2t-p)(J_0+pJ_1/2).
\end{equation}
The coefficients in ascending powers of \(p\) are
\[
 g_0(1-t),\quad g_0(2-t)+tJ_0,\quad
 \frac{g_0(5-t)}4+\frac{tJ_1-J_0}{2},\quad \frac{g_0-J_1}4 .
\]

\begin{lemma}\label{lem:cubic}
Let \(P(t,p)\) be the right side of \eqref{eq:pol} with \(L=G\), so that
\(g_0=G(t)\), \(J_0=g_0(1-\log g_0)\), and \(J_1=g_0(1-g_0/2)\).
There exists \(\Delta>0\) such that for \(0\le t\le2\) and \(p\ge-2\),
\[
                    P(t,p)\ge \tfrac{329}{500}(p-4t/53)+\Delta .
\]
\end{lemma}
\begin{proof}
The interval calculation in Appendix~\ref{sec:cert} covers \(0\le t\le2\). On each \(t\)-interval it gives a positive lower bound for \(P-\tfrac{329}{500}(p-4t/53)\), using Bernstein coefficients on \([-2,128]\) and Taylor coefficients on \([128,\infty)\). The smallest of the finitely many bounds gives \(\Delta\).
\end{proof}

\begin{cor}\label{cor:cubic}
The weight \(G(z)=\min(1,\tau/z)\) with \(\tau=99/500\) gives \(D_3<102/49\).
\end{cor}
\begin{proof}
For \(0<t\le2\), divide the bound in Lemma~\ref{lem:cubic} by \(t\) and use \(P(t,ht)=tR_2(h,t)\). This gives
\[
 R_2(h,t)\ge c(h-T_0)+\Delta/2,\qquad
 c=329/500,\qquad T_0=4/53.
\]
For the uniform cutoff estimate take \(L=G_\epsilon\) in \eqref{eq:pol}. For \(t\le\tau\), monotonicity of the cutoff gives \(J_0\le g_0\) and \(J_1\le g_0/2\). For \(\tau<t\le2\) take \(2\epsilon<\tau\). Then \(g_0=\tau/t\ge\tau/2\) and the moments of the original weight give
\[
 J_0\le g_0(1-\log g_0),\qquad J_1\le g_0(1-g_0/2).
\]
In both ranges the cubic coefficient is at least \(c_\tau g_0\) and all coefficients are \(O_\tau(g_0)\). For \(p\ge0\), factor \(p\) from the nonconstant terms and bound the remaining quadratic from below to get \(-C_\tau g_0p\) as a lower bound for their sum. For \(-2\le p\le0\), the absolute sum is \(O_\tau(g_0|p|)\). The constant term is at least \(-g_0t\). Dividing by \(t\) gives \(R_{2,\epsilon}\ge-C_\tau(1+|h|)\).

Both bounds in \eqref{eq:assumball} now hold. Applying \eqref{eq:dimension-test} to the affine minorant gives \(\xi=(s-2)/(s-1)\le4/53-\Delta/(2c)\). The margin \(\Delta/(2c)\) is independent of the set \(K\). Taking the supremum in Theorem~\ref{th:approx} therefore gives \(D_3<1+(1-4/53)^{-1}=102/49\).
\end{proof}

\subsection{Asymptotic sharpness of the scalar inequalities}
For \(m=d-1\ge2\), let \(\mathcal E_m\) be the supremum of all \(u\ge0\) for which a probability law \(\nu\) on \(\R\) with finite first moment satisfies
\[
 \frac{u}{1+u}\le\int h\,d\nu(h),\qquad \int B_0(h)\,d\nu(h)\le0
\]
for every pair \(G,B_0\) in Proposition~\ref{prop:ball} with \(B_0\) continuous.

For a set \(K\) as in Section~\ref{sec:trim} whose normalised equilibrium measure has exact dimension \(s>d-1\), consider the laws of \(h\) under \(\gamma_\rho\) as \(\rho\downarrow0\). Lemma~\ref{lem:trim} bounds \(h\) on \(\mathcal G_\beta\), and \(W|h|\le C_d|H|\) on its complement. Since \(\int\psi W\sim(s-d+2)\log(1/\rho)\), the same lemma gives uniform integrability of the first moments along any sequence \(\rho\downarrow0\). Hence the laws are tight and expectations of continuous functions of at most linear growth pass to each weak limit. Equation~\eqref{eq:mean-curvature} and Proposition~\ref{prop:ball} give the two constraints above with \(u=s-(d-1)\).

\begin{theorem}\label{th:obstruction}
Let \(A_m=((m+1)/(m-1))^{m+1}\). Then
\[
 \mathcal E_m\ \ge\ \frac{m}{(m-1)A_m-1},\qquad
 \lim_{m\to\infty}\mathcal E_m=e^{-2}.
\]
In dimension three, \(1/13\le\mathcal E_2<4/49\).
\end{theorem}
\begin{proof}
In \eqref{eq:scalar-endpoint} the coefficient of the integral vanishes at both \(h=0\) and \(h=H_m:=m/(m-1)\). Taking the admissible endpoint \(t=2\) gives
\[
 R_m^G(0,2)=-\tfrac12G(2),\qquad R_m^G(H_m,2)=\tfrac12 A_mG(2).
\]
Let \(h\) take the value \(H_m\) with probability \(1/(1+A_m)\) and zero otherwise. For this distribution, \(R_m^G(h,2)\) has mean zero for every \(G\). Every Borel minorant \(B_0\) satisfying the hypotheses of Proposition~\ref{prop:ball} therefore has nonpositive mean. The mean of \(h\) is \(H_m/(1+A_m)\). Solving \(u/(1+u)=H_m/(1+A_m)\) gives the claimed lower bound, which equals \(1/13\) when \(m=2\).

For the upper bounds, the affine minorant in Corollary~\ref{cor:cubic} gives \(u/(1+u)\le4/53-\Delta/(2c)\) for every probability measure in the definition of \(\mathcal E_2\). Thus \(\mathcal E_2<4/49\). For \(m\ge3\), convexity and monotonicity of the minorant in \eqref{eq:expbound} give \eqref{eq:dimension-ratio} with \(\xi=u/(1+u)\), so \(\mathcal E_m\le t_m/(1-t_m)<e^{-2}\). Since \(A_m\to e^2\), the lower bound tends to \(e^{-2}\) as well.
\end{proof}

Both values of \(h\) in the two-point distribution occur for harmonic functions. A nonconstant affine function on a ball where it is positive has \(H_{nn}/W=0\). For the Newtonian kernel \(|x|^{2-d}\) away from its pole, \(H_{nn}/W=m/(m-1)\). Both have equal tangential Hessian eigenvalues. Whether the two-point distribution in the proof can arise as a limit of the distributions of \(h\) for regularisations of \(1-u_K\) remains open.

\section{Approximation by self-similar sets}\label{sec:period}
To prove Theorem~\ref{th:approx}, we must control the dimensions of the approximating measures as well as their weak limit. A subset of small positive equilibrium mass can determine the upper Hausdorff dimension of the limiting measure.

Fix a compact nonpolar set \(E\) as in Theorem~\ref{th:approx}. A fixed dilation about the origin gives \(E\subset B(0,1/4)\), so we can use \(B=B(0,1)\) as the parent ball throughout the construction. Let \(q=d-2\), \(\mu=\mu_E\), and \(\alpha=\bdim\mu\). Suppose first that \(\alpha>q\) and fix \(q<s<\alpha\). There is a compact set \(F\subset E\) of positive \(\mu\)-mass such that
\[
 \sigma=\frac{\mu|_F}{\mu(F)},\qquad \sigma(B(x,r))\le C_F r^s
 \quad(x\in\R^d,\ r>0).
\]
Indeed, the lower local dimension of \(\mu\) exceeds \(s\) on a set of positive mass. On a subset of positive mass there is a common \(r_0>0\) such that \(\mu(B(y,r))\le r^s\) for every \(y\) in the subset and every \(0<r<r_0\). Choose a compact subset \(F\) of positive mass. Any ball meeting \(F\) lies in a ball of twice its radius centred on \(F\), which gives the estimate for \(\sigma\). All logarithms in this section are to base two, and \(E,F,s,d\) are fixed as \(n\to\infty\). Section~\ref{subsec:completion} treats the case \(\alpha=q\).

For each self-similar approximation, let \(r_i\) be the contraction ratio of the \(i\)th similarity and \(P_i\) the equilibrium mass of the corresponding first-generation piece. We shall estimate the entropy and the mean logarithmic contraction
\[
 H(P)=-\sum_iP_i\log P_i,\qquad
 \Lambda=\sum_iP_i\log(1/r_i).
\]
We seek a lower bound for \(H(P)/\Lambda\) that can be made arbitrarily close to \(s\). We choose much smaller contraction ratios near \(F\) than elsewhere. The pieces near \(F\) then account for most of \(\Lambda\), even when \(\mu(F)\) is small. We use Brownian motion to compare the equilibrium mass of these pieces with the restriction of \(\mu\) to \(F\). The ball bound for this restriction gives a lower bound for \(H(P)\). Lemma~\ref{lem:prefix} allows us to use this estimate at every generation.

\subsection{Scales of large capacity}\label{subsec:capacity-scales}
Fix \(q<t<s\). For \(x\) distributed according to \(\sigma\), let \(Q_j(x)\) be the half-open dyadic cube of side length \(2^{-j}\) containing \(x\), and define
\[
 a_j(x)=-\log\sigma(Q_j(x)),\qquad v_j(x)=\inf_{k\ge j}(a_k(x)-tk).
\]
The ball bound for \(\sigma\) gives \(a_k\ge sk-O(1)\). There are \(O(2^{dn})\) level-\(n\) cubes meeting \(E\), so \(\sigma\{a_n>(d+1)n\}=o(1)\). Choose an integer \(C_0\) with \((s-t)C_0>d+2\). Then \(v_{C_0n}-v_n>n\) with probability tending to one.

Call a level \(j\) regular at \(x\) if \(v_j=a_j-tj\). The sequence \(v_j\) can increase only at a regular level, and the increase is at most \(a_{j+1}-a_j\). Within any level-\(j\) cube the dyadic subcubes for which \(a_{j+1}-a_j>3\log n\) have total conditional mass at most \(2^d n^{-3}\). Summing this bound over \(n\le j<C_0n\), we see that with probability \(1-o(1)\) no increase exceeds \(3\log n\). Since the total increase exceeds \(n\) with probability \(1-o(1)\), at least \(c n/\log n\) levels are regular with the same probability.

Let \(u_j\) be the conditional probability, given \(Q_j(x)\), that \(j\) is regular. The expected number of regular levels with \(u_j<(\log n)^{-2}\) is at most \(C_0n/(\log n)^2\). By Markov's inequality, with probability \(1-o(1)\) there remain at least \(c' n/\log n\) regular levels with \(u_j\ge(\log n)^{-2}\).

At each such level, restrict \(\sigma|_{Q_j(x)}\) to the points where \(j\) is regular and normalise to a probability. Each level-\(k\) subcube, \(k\ge j\), has mass at most \(u_j^{-1}2^{-t(k-j)}\) under this probability, since a regular point in the subcube satisfies \(a_k-a_j\ge t(k-j)\). Covering balls by a bounded number of grid cubes of comparable size gives the corresponding bound for balls. Integration in the radius gives Newtonian energy at most \(C u_j^{-1}2^{qj}\) since \(t>q\). The probability is supported in \(E\cap\bar B(x,\sqrt d\,2^{-j})\), so this intersection has capacity at least \(c 2^{-qj}/(\log n)^2\). After shifting \(j\) by a fixed integer to account for \(\sqrt d\) and omitting a bounded number of endpoint terms, we obtain
\begin{equation}\label{eq:caprich}
 \sum_{j=n}^{C_0n}2^{qj}\capn(E\cap\bar B(x,2^{-j}))
                       \ge c n/(\log n)^3
\end{equation}
on a subset of \(F\) of \(\sigma\)-mass \(1-o(1)\). Each summand is bounded by a dimensional constant. The set on which \eqref{eq:caprich} holds is Borel, since the capacity of the intersection of \(E\) with a closed ball of fixed radius is upper semicontinuous in its centre.

\subsection{Choice of centres and contraction ratios}\label{subsec:child-sites}
Fix \(0<\eta<1\). Divide the levels \([n,C_0 n]\) into \(J=O(C_0/\eta)\) bands of length at most \(\eta n+2\), in order of decreasing radius. Let \(h_\ell\) and \(b_\ell\) be the smallest and largest radii in band \(\ell\). Then \(b_\ell/h_\ell\le2^{\eta n+2}\), and \(b_\ell\le h_j\) for \(j<\ell\). At each point of \(F\) satisfying \eqref{eq:caprich}, some band contributes at least \(W_n=c n/(J(\log n)^3)\) to the sum. Assign the point to the first such band and let \(F_\ell\) be the set assigned to band \(\ell\).

We need two consecutive intervals of radii in each band, one for each order in which Brownian motion can hit \(E\) and its approximation (Section~\ref{subsec:matching}). Let \(N=\lfloor n^{1/10}\rfloor\) and \(w_n=W_n/(10N)\). At each \(z\in F_\ell\), choose \(3N\) increasing dyadic radii \(\rho_a(z)\in[h_\ell,b_\ell]\) such that the sum of normalised capacities between successive radii is at least \(w_n\). For example, take the first radius at which the cumulative sum reaches each successive multiple of \(2w_n\). Each summand is bounded by a dimensional constant, so the ratio of successive radii is at least \(2^{c w_n}\) for large \(n\). Let \(O_{\ell,a}=\bigcup_{z\in F_\ell}B(z,\rho_a(z))\). In each nonempty band choose an index \(a=a(\ell)\) such that
\[
 U_\ell=O_{\ell,a},\qquad V_\ell=O_{\ell,a+1},\qquad
 W_\ell=O_{\ell,a+2},\qquad \mu(W_\ell\setminus U_\ell)\le 2/N.
\]
Such a triple exists since the sets \(O_{\ell,a}\) are nested and \(\mu\) is a probability. The gap between the corresponding concentric balls gives
\begin{equation}\label{eq:buffer}
 \dist(W_\ell^c,V_\ell)\ge(2^{cw_n}-1)h_\ell .
\end{equation}
Let \(F_n\) consist of the points of \(F\) that lie in some \(U_\ell\) and in none of the differences \(W_j\setminus U_j\). Each \(F_\ell\) lies in \(U_\ell\), and \(J\) is fixed as \(n\to\infty\), so \(\mu(F\setminus F_n)=o(1)\). Assign each point of \(F_n\) to the least \(\ell\) for which it lies in \(U_\ell\). A point of class \(\ell\) thus lies outside every earlier \(W_j\).

Choose the fine centres in increasing order of \(\ell\). From \(E\cap V_\ell\) remove each earlier \(V_j\) and the closed \(3h_j\)-neighbourhood of the centres chosen at that stage. Take a maximal \(h_\ell\)-separated set in what remains as the centres of class \(\ell\). By \eqref{eq:buffer}, every point of \(F_n\) of class \(\ell\) remains available at this stage and hence lies within \(h_\ell\) of a centre of this class.

Let \(k=2^{-\sqrt n}\). To choose the coarse centres, start Brownian motion \(X\) uniformly on \(\partial B(0,2)\). Let \(T\) be its first hitting time of \(E\), let \(H_F=\{T<\infty,\ X_T\in F\}\), and let \(\tau_n\) be its first entrance time into the closed \(k\)-neighbourhood of \(E\). On \(H_F\), path continuity on \([0,T]\) gives \(\tau_n\uparrow T\) and \(\sup_{\tau_n\le u\le T}|X_u-X_T|\to0\). Choose \(\delta_n\downarrow0\) so slowly that \(k=o(\delta_n)\) and
\begin{equation}\label{eq:coarse-oscillation}
 \Prob\left(H_F\cap
 \left\{\sup_{\tau_n\le u\le T}|X_u-X_T|>\delta_n/2\right\}\right)=o(1).
\end{equation}
For the coarse centres, take a maximal \(k\)-separated set in \(E\cap\{\dist(\cdot,F)\ge\delta_n\}\). All fine centres lie within \(2^{-n}\) of \(F\). Thus any two distinct centres are separated by at least a fixed multiple of the larger of their two mesh sizes.

Denote the centres by \(z_i\) and their mesh sizes by \(m_i\). A fine centre of class \(\ell(i)\) has \(m_i=h_{\ell(i)}\), and a coarse centre has \(m_i=k\). To choose the contraction ratios, consider the contribution to the energy of \(\mu\) from pairs at distance at most \(2k\),
\[
 \mathcal T(k)=\iint_{|x-y|\le2k}|x-y|^{-q}\,d\mu(x)d\mu(y).
\]
Since \(\mu\) has finite energy, \(\mathcal T(k)\to0\). Also \(w_n\to\infty\), so we can choose \(L_n\uparrow\infty\) slowly enough that \(L_n^q\mathcal T(k)\to0\), \(w_n/L_n^q\to\infty\), and \(\log L_n=o(n)\). Define the similarities by
\[
 S_i(x)=z_i+r_ix,\qquad r_i=m_i/L_n .
\]
For large \(n\), their attractor \(K_n\) lies in \(B(0,1/2)\). Each piece \(S_i K_n\) lies within \(k\) of its centre \(z_i\in E\) since \(r_i\le k\). The separation of the centres gives a fixed \(c>0\) such that the balls \(S_i(cL_n\overline B)\) are pairwise disjoint and contained in \(B\) for all sufficiently large \(n\).

\subsection{Convergence of capacities and equilibrium measures}\label{subsec:charge}
Assign each point of \(F_n\) to a nearest fine centre of its class and each point of \(E\cap\{\dist(\cdot,F)\ge\delta_n\}\) to a nearest coarse centre. Break ties by the index of the centre. These two sets together have \(\mu\)-mass tending to one, since \(\mu(F\setminus F_n)=o(1)\), \(F\) is closed, and \(\delta_n\downarrow0\). Let \(\pi_i\) be the mass assigned to \(z_i\) divided by the total mass assigned. We use \(\pi_i\) to estimate the capacity of \(K_n\). The entropy estimate will use the equilibrium masses \(P_i=\mu_{K_n}(S_iK_n)\).

Two points assigned to \(z_i\) are at distance at most \(2m_i\le 2k\). Hence
\begin{equation}\label{eq:energytail}
 \sum_i\pi_i^2m_i^{-q}\le C \mathcal T(k),\qquad
 \sum_i\pi_i^2r_i^{-q}\le C L_n^q\mathcal T(k)=o(1).
\end{equation}

Let \(\beta_n\) be the Bernoulli measure on \(K_n\) with weights \(\pi_i\), and let \(C_n\) be its energy integral over pairs with different first digits. Sample \(x\) from the normalised restriction of \(\mu\) to the assigned set. If \(x\) is assigned to \(z_i\), sample \(u\) from the image of \(\beta_n\) under \(S_i\). Then \(u\) has law \(\beta_n\). Take an independent pair \((y,v)\) with the same law as \((x,u)\). If \(x,y\) are assigned to distinct centres \(z_i,z_j\), then \(|x-y|\le |z_i-z_j|+m_i+m_j\), and
\[
 |u-v|\ge |z_i-z_j|-(m_i+m_j)/(2L_n)\ge c|x-y|
\]
for all large \(n\), by separation of the centres. The contribution to \(C_n\) from \(|x-y|\le a\) is therefore bounded by \(C\mathcal T(a/2)\), uniformly in \(n\). On \(|x-y|>a\), both displacements are \(O(k)\), so for fixed \(a>0\) the difference \(\Phi(u-v)-\Phi(x-y)\) tends uniformly to zero. The normalisation factor for the assigned set tends to one. Taking \(n\to\infty\) and then \(a\downarrow0\) gives \(\limsup_n C_n\le I(\mu)\).

Let \(\gamma_n=\sum_i\pi_i^2r_i^{-q}=o(1)\). For large \(n\), two independent digit sequences coincide with probability zero since \(\sum_i\pi_i^2\le \gamma_n<1\). By homogeneity of the Newtonian kernel, the pairs whose first difference follows exactly \(j\) common digits contribute \(\gamma_n^j C_n\) to the energy. Thus \(I(\beta_n)=C_n/(1-\gamma_n)\). In particular, \(K_n\) is nonpolar for large \(n\) and \(\limsup_n I(\beta_n)\le I(\mu)\).

Every weak limit of probabilities supported on \(K_n\) is supported on \(E\), since \(K_n\) lies in the closed \(k\)-neighbourhood of \(E\). Lower semicontinuity of energy and uniqueness of the minimising probability now give
\begin{equation}\label{eq:econv}
 \capn K_n\longrightarrow\capn E,\qquad
 \mu_{K_n}\rightharpoonup\mu_E,\qquad e_{K_n}\rightharpoonup e_E ,
\end{equation}
where \(e_K=(\capn K)\mu_K\) is the capacitary measure.

\subsection{Comparison of Brownian hitting distributions}\label{subsec:matching}
For the Brownian motion \(X\) in \eqref{eq:coarse-oscillation}, let \(T_n\) be its first hitting time of \(K_n\). On \(\{T_n<\infty\}\), let \(I_n\) be the index of the unique piece containing \(X_{T_n}\). The following estimate compares \(X_T\) with \(z_{I_n}\) at the scale \(b_{\ell(I_n)}\).

\begin{lemma}\label{lem:hitmatch}
Let \(H_n=\{T_n<\infty,\ I_n\ {\rm fine}\}\). For a constant \(C\) independent of \(n\), the event
\[
 \mathcal A_n=\{T,T_n<\infty,\ X_T\in F_n,\ I_n\ {\rm fine},\
            |X_T-z_{I_n}|\le C b_{\ell(I_n)}\}
\]
satisfies \(\Prob(H_F\setminus\mathcal A_n)+\Prob(H_n\setminus\mathcal A_n)\to0\).
\end{lemma}
\begin{proof}
Since the starting point is uniform on the enclosing sphere, the first hitting distributions on \(E\) and \(K_n\), restricted to finite hitting times, are the same fixed multiple of \(e_E\) and \(e_{K_n}\), respectively. On \(H_F\), if \(X\) hits a coarse piece before \(T\), it does so between \(\tau_n\) and \(T\) since every piece lies in the closed \(k\)-neighbourhood of \(E\). At the hitting time the path is at least \(\delta_n-k\) from \(F\). By \eqref{eq:coarse-oscillation}, the probability of such a hit on \(H_F\) is \(o(1)\).

We first give an estimate that applies to either order of the hitting times. For compact \(A\subset\bar B(z,R/4)\), Brownian motion started on \(\partial B(z,R)\) has probability at least \(c R^{-q}\capn A\) of hitting \(A\) before leaving \(B(z,MR)\), where \(M\) is a sufficiently large dimensional constant. Indeed, the probability of ever hitting \(A\) is at least \(c_d(5R/4)^{-q}\capn A\) on the inner sphere and at most \(c_d((M-1/4)R)^{-q}\capn A\) on the outer sphere. By the strong Markov property at the exit time, their difference is a lower bound for the required probability.

Suppose now that \(A_j\subset\bar B(z,R_j/4)\) for \(1\le j\le J_*\) and \(M R_j\le R_{j+1}\) for \(1\le j<J_*\). A path starting inside the first sphere must cross the spheres of radii \(R_j\) in order before leaving \(B(z,M R_{J_*})\). At the first crossing of each sphere, apply the preceding estimate up to the exit from \(B(z,M R_j)\). By the strong Markov property, the probability of reaching the outer boundary without hitting \(\bigcup_j A_j\) is at most
\[
 \prod_{j=1}^{J_*}(1-c R_j^{-q}\capn A_j)
 \le \exp\left(-c\sum_{j=1}^{J_*}R_j^{-q}\capn A_j\right).
\]
For dyadic radii, one residue class of levels modulo \(\lceil\log M\rceil+1\) accounts for a fixed fraction of the capacity sum and gives the required spacing. Multiplying the radii by a fixed factor changes the normalised sum by a constant factor. Omitting a bounded number of endpoint levels reduces the sum by at most \(O(1)\).

First suppose \(T<T_n\) and \(X_T=y\in F_n\). These conditions are measurable at \(T\). Let \(\ell\) be the class of \(y\) and \(a=a(\ell)\) the index chosen in Section~\ref{subsec:child-sites}. Since \(y\in U_\ell\), there is a \(z\in F_\ell\) with \(y\in B(z,\rho_a(z))\). A countable subcover allows a measurable choice of \(z\). The ball \(B(z,\rho_{a+1}(z)/2)\) lies in \(V_\ell\) and every point of the ball is within \(2b_\ell\) of \(y\). For \(j<\ell\), we have \(y\in W_j^c\) and \(b_\ell\le h_j\), so \eqref{eq:buffer} keeps the ball outside both \(V_j\) and the \(3h_j\)-neighbourhood of the centres of class \(j\). Thus every point of \(E\) in the ball lies within \(h_\ell\) of a centre of class \(\ell\). The balls of later classes have centres outside \(V_\ell\) and radii \(r_i=o(h_\ell)\). Coarse pieces lie at distance at least \(\delta_n-O(k)\) from \(F\). Consequently, only pieces of class \(\ell\) can meet \(B(z,\rho_{a+1}(z)/2)\).

Let \(A\subset E\) be a compact nonpolar subset of this ball. Assign each point of \(A\) to a nearest centre of class \(\ell\). If its normalised equilibrium measure gives mass \(a_i\) to the points assigned to \(z_i\), distribute \(a_i\) on \(S_iK_n\) according to the image of \(\beta_n\) under \(S_i\), as in Section~\ref{subsec:charge}. As in the estimate for \(C_n\), separation bounds the energy from pairs in different pieces by \(CI(\mu_A)=C/\capn A\). All the points assigned to \(z_i\) lie in \(\bar B(z_i,h_\ell)\), so evaluating \(\Phi*e_A\le1\) at \(z_i\) gives \(a_i\le C h_\ell^q/\capn A\). The energy from pairs in the same piece satisfies
\[
 I(\beta_n)(L_n/h_\ell)^q\sum_i a_i^2
 \le I(\beta_n)(L_n/h_\ell)^q\max_i a_i
 \le C L_n^q/\capn A .
\]
Here \(I(\beta_n)\) is bounded independently of \(n\). The union of the pieces used in this construction therefore has capacity at least \(c L_n^{-q}\capn A\) and lies within \(C h_\ell\) of \(A\), uniformly in \(A\) and \(\ell\). Polar sets contribute zero to the capacity sum.

Consider the dyadic radii from \(\rho_a(z)\) to \(\rho_{a+1}(z)/2\). For each radius \(2^{-j}\) in this interval, apply the preceding construction to \(E\cap\bar B(z,2^{-j})\) and use the resulting union of pieces as \(A_j\) in the hitting estimate. Choosing \(R_j\) to be a fixed multiple of \(2^{-j}\) accounts for the displacement \(C h_\ell\). We may omit a bounded number of levels at either end so that \(y\) lies inside the first sphere and the last outer sphere lies inside \(B(z,\rho_{a+1}(z)/2)\). The original capacity sum on the remaining levels is at least \(c w_n-O(1)\). By the strong Markov property at \(T\), the conditional probability of reaching the outer sphere without hitting \(K_n\) is at most \(C\exp(-c w_n/L_n^q)=o(1)\), uniformly in \(y\). If the path hits \(K_n\) before reaching that sphere, its first hit is in a class-\(\ell\) piece whose centre is within \(O(b_\ell)\) of \(y\).

Next suppose \(T_n<T\) and \(I_n\) is fine. These conditions are measurable at \(T_n\). Let \(\ell=\ell(I_n)\) and \(a=a(\ell)\). For each centre \(z_i\) of this class, fix \(z\in F_\ell\) such that \(z_i\in B(z,\rho_{a+1}(z))\), as allowed by the definition of \(V_\ell\). For the choice corresponding to \(I_n\), we have \(|X_{T_n}-z|\le\rho_{a+1}(z)+O(h_\ell/L_n)\). Apply the hitting estimate from beyond this radius to \(\rho_{a+2}(z)\), now with the sets \(E\cap\bar B(z,2^{-j})\) themselves. The strong Markov property at \(T_n\) shows that the conditional probability of leaving \(B(z,\rho_{a+2}(z))\) without hitting \(E\) is at most \(C\exp(-c w_n)=o(1)\), uniformly in \(X_{T_n}\). If the path hits \(E\) before leaving this ball, then \(T<\infty\) and \(|X_T-z_{I_n}|\le C b_\ell\). Finally, on \(T=T_n<\infty\) with \(X_T\in F_n\), the common hitting point lies in a fine piece, so \(|X_T-z_{I_n}|\le r_{I_n}\).

Together with the estimate for coarse pieces and \(\mu(F\setminus F_n)=o(1)\), these cases give \(\Prob(H_F\setminus\mathcal A_n)=o(1)\). Conversely, for any fixed \(u>0\), all fine pieces eventually lie in the closed \(u\)-neighbourhood of \(F\). Weak convergence of the capacitary measures in \eqref{eq:econv}, followed by \(u\downarrow0\), gives \(\limsup_n\Prob(H_n)\le\Prob(H_F)\). Since \(\mathcal A_n\subset H_n\), this proves the second estimate.
\end{proof}

\subsection{First-generation entropy}\label{subsec:first-entropy}
Recall that \(P_i=\mu_{K_n}(S_iK_n)\). The contribution of the event \(\mathcal A_n\) to \(P_i\) is
\[
 M_i=\frac{\Prob(\mathcal A_n,\ I_n=i)}{\Prob(T_n<\infty)}\le P_i .
\]
The denominator tends to \(\Prob(T<\infty)>0\) by \eqref{eq:econv}. Lemma~\ref{lem:hitmatch} gives \(M=\sum_i M_i\to\mu(F)\) and \(\sum_{i\ {\rm fine}}(P_i-M_i)=o(1)\). For a fine piece \(i\) of class \(\ell=\ell(i)\), the event in the numerator requires \(X_T\in F\cap\bar B(z_i,C b_\ell)\). The hitting distribution on \(E\) is proportional to \(\mu_E\), so the estimate for \(\mu|_F\) on balls gives
\[
 M_i\le C_F b_\ell^s\le C_F\,2^{s(\eta n+2)}m_i^s .
\]
By concavity of entropy,
\[
 H(P)\ge\sum_{M_i>0}M_i\log(M/M_i)
 \ge s\sum_{i\ {\rm fine}}P_i\log(1/m_i)-s\eta n-O(1)-o(n).
\]
In the second inequality, replacing \(M_i\) by \(P_i\) changes the sum by \(o(n)\), since \(\sum_{i\ {\rm fine}}(P_i-M_i)=o(1)\) and \(\log(1/m_i)\le C_0n\). The coarse centres contribute \(O(\sqrt n)\) to \(\sum_iP_i\log(1/m_i)\), and replacing the mesh sizes \(m_i\) by the contraction ratios \(r_i\) adds \(\log L_n=o(n)\). Since \(\Lambda\ge(\mu(F)-o(1))n\), we obtain
\begin{equation}\label{eq:entquot}
 H(P)/\Lambda\ge s-O_F(\eta)-o(1).
\end{equation}

\subsection{Exact dimensionality}\label{subsec:exact-dimension}
We next relate \eqref{eq:entquot} to the exact dimension of the normalised equilibrium measure. Fix \(n\) sufficiently large. Each point of \(K_n\) has a unique coding by an infinite sequence of indices. Let \(\lambda\) be the distribution of this sequence under \(\mu_{K_n}\), and let \(\theta\) be the left shift. For a finite word \(w\), let \([w]\) be its cylinder, \(wA\) the set obtained by prefixing \(w\) to the sequences in \(A\), and \(R_w\) the product of the contraction ratios along \(w\). Since the first-generation balls admit enlargement by \(cL_n\), Lemma~\ref{lem:prefix} gives \eqref{eq:prefix} with \(\epsilon_n\to0\). Thus the conditional probability \(\lambda(wA)/\lambda([w])\) lies between \((1-\epsilon_n)\lambda(A)\) and \((1+\epsilon_n)\lambda(A)\).

For conservative planar conformal systems, Urba\'nski and Zdunik construct an invariant probability whose density relative to harmonic measure is bounded above and bounded away from zero \cite[Theorem~2.7]{UZ}. Here \eqref{eq:prefix} gives bounds tending uniformly to one as the separation increases. Let \(\nu\) be any weak limit of the Ces\`aro averages of \(\theta_*^j\lambda\). This probability is invariant under \(\theta\). Summing \eqref{eq:prefix} over prefixes of length \(j\) and passing to the limit gives \((1-\epsilon_n)\lambda\le\nu\le(1+\epsilon_n)\lambda\), first on cylinders and then on Borel sets. The conditional distribution of the tail under \(\nu\) after any prefix \(w\) satisfies the same bounds. Indeed, apply \eqref{eq:prefix} after prefixing \(w\) by each word of length \(j\), then sum over these words and take the Ces\`aro limit.

These bounds give \(\nu(A\cap\theta^{-k}D)\ge c_n\nu(A)\nu(D)\) for any event \(A\) depending on the first \(k\) digits and any Borel event \(D\). For an invariant event \(I\), take \(D=I^c\) and choose events \(A_k\) depending on the first \(k\) digits with \(\nu(A_k\mathbin{\triangle} I)\to0\). By invariance, \(\nu(A_k\cap\theta^{-k}I^c)=\nu(A_k\cap I^c)\to0\). Hence \(\nu(I)\nu(I^c)=0\). Thus \(\nu\) is ergodic.

Under \(\nu\), the conditional probability of digit \(i\) after any prefix lies between \((1-\epsilon_n)P_i\) and \((1+\epsilon_n)P_i\). Hence the conditional entropy of the next digit is at least \((1-\epsilon_n)H(P)-\log(1+\epsilon_n)\). The mean logarithmic contraction under \(\nu\) is at most \((1+\epsilon_n)\Lambda\). By the Shannon--McMillan--Breiman and Birkhoff theorems \cite[\S\S2.2, 6.2]{Petersen}, for \(\nu\)-almost every sequence the ratio \(\log\nu([w])/\log R_w\) along its successive prefixes converges to the entropy rate divided by the mean logarithmic contraction. Equip the space of sequences with the metric that assigns to two distinct sequences with longest common prefix \(w\) the distance \(R_w\). Balls in this metric are cylinders, and successive values of \(-\log R_w\) differ by at most \(\max_i\log(1/r_i)\). The limit therefore gives the exact dimension of \(\nu\) in this metric. Separation of the first-generation pieces makes the coding map bi-Lipschitz. Since the densities of \(\nu\) and \(\lambda\) relative to each other are bounded, the normalised equilibrium measure \(\mu_{K_n}\) has the same exact dimension \(s(K_n)\) in \(\R^d\). In particular,
\[
 s(K_n)\ge
 \frac{(1-\epsilon_n)H(P)-\log(1+\epsilon_n)}
      {(1+\epsilon_n)\Lambda}.
\]
For fixed \(s,F,\eta\), \eqref{eq:entquot} and \(\Lambda\to\infty\) yield \(\liminf_n s(K_n)\ge s-C_F'\eta\). The constant \(C_F'\) is independent of \(\eta\), since the term \(s\eta n\) is divided by \(\Lambda\ge(\mu(F)-o(1))n\).

\subsection{Completion of the approximation}\label{subsec:completion}
For \(\alpha>q\), choose \(s^{(j)}\uparrow\alpha\) with \(q<s^{(j)}<\alpha\). For each \(j\), fix \(F^{(j)}\) as above, choose \(\eta_j\) with \(C_{F^{(j)}}'\eta_j<1/j\), and construct \(K_n\) with these choices. For all sufficiently large \(n\), we have \(s(K_n)\ge s^{(j)}-2/j\), and the closed first-generation balls enlarged by the prescribed factor \(A_j\) are disjoint and contained in \(B\). By \eqref{eq:econv}, the capacity is within \(1/j\) of \(\capn E\) and the normalised equilibrium measure is within \(1/j\) of \(\mu_E\) in the bounded Lipschitz distance, which metrises weak convergence on \(\overline B\). Choose one such \(K_n\) for each \(j\).

For every compact nonpolar \(K\), the potential bound \(\Phi*\mu_K\le1/\capn K\) gives \(\mu_K(B(x,r))\le r^q/(c_d\capn K)\), so \(\bdim\mu_K\ge q\). It remains to consider \(\alpha=q\). Choose \(k_n\downarrow0\) and take a maximal \(k_n\)-separated set in all of \(E\). Assign each point of \(E\) to a nearest centre, and let \(\pi_i\) be the \(\mu\)-mass assigned to centre \(i\). Use the same contraction ratio \(r_i=k_n/L_n\) at every centre. By \eqref{eq:energytail} with \(m_i=k_n\), we can take \(L_n\uparrow\infty\) slowly enough that \(\sum_i\pi_i^2 r_i^{-q}=o(1)\). The Bernoulli measures \(\beta_n\) then have finite energy for sufficiently large \(n\), and the argument of Section~\ref{subsec:charge} gives \eqref{eq:econv}. The \(k_n\)-separation of the centres allows enlargement of the first-generation balls by \(cL_n\), so Lemma~\ref{lem:prefix} and Section~\ref{subsec:exact-dimension} give exact dimensionality. The ball bound above gives \(s(K_n)\ge q=\alpha\). Choose a subsequence along which the first-generation balls admit the prescribed enlargements \(A_j\).

In both cases we now undo the fixed dilation \(x\mapsto a x\). Dilation by \(a\) multiplies capacity by \(a^{d-2}\) and takes normalised equilibrium measures to their pushforwards. Dimensions and relative enlargements are invariant under dilation. The inverse image of \(B\) is a common parent ball.

The approximation for each \(E\), together with Lemma~\ref{lem:reduce}, shows that the supremum of the dimensions of the approximating measures is at least \(D_d\). For the reverse inequality, let \(K\) be a nonpolar self-similar set satisfying \eqref{eq:separation}. Its complement is connected, since any two points in the complement lie outside all the disjoint closed cylinder balls at sufficiently large depth and can be joined by a path avoiding those balls. The hitting distribution from an enclosing sphere and the strong maximum principle (Section~\ref{sec:entropy}) show that the normalised equilibrium measure and harmonic measure from each pole in the complement have the same null sets. Hence each exact dimension in the stated supremum is at most \(D_d\). This proves Theorem~\ref{th:approx}.

\appendix
\section{Interval arithmetic for the cubic inequality}\label{sec:cert}
Lemma~\ref{lem:cubic} requires a uniform positive lower bound for
\[
 P(t,p)-c(p-T_0t),\qquad 0\le t\le2,\quad p\ge-2,
 \qquad c=\tfrac{329}{500},\quad T_0=\tfrac{4}{53}.
\]
For each interval of \(t\), the code below uses Arb real-ball arithmetic \cite{Arb} to enclose the coefficients of this cubic in \(p\). The initial split at \(t=99/500\) separates the two formulas for the weight. All subdivision endpoints are rational. Each arithmetic operation returns an enclosure of its range over the given argument intervals, and a positivity test succeeds only if the resulting enclosure lies in \((0,\infty)\).

On a subinterval \([u,v]\) of \([-2,128]\), the Bernstein coefficients of a cubic \(F\) are
\[
 F(u),\quad F(u)+(v-u)F'(u)/3,\quad
 F(v)-(v-u)F'(v)/3,\quad F(v).
\]
Their minimum is a lower bound for \(F\) on \([u,v]\). For \(p\ge128\), the code verifies that all four Taylor coefficients at \(128\) are positive. The constant coefficient then bounds \(F\) below on that half-line. The minimum of these finitely many positive lower bounds gives \(\Delta\) in Lemma~\ref{lem:cubic}.

The verification uses Python~3 and \href{https://pypi.org/project/python-flint/0.9.0/}{\texttt{python-flint} 0.9.0}. The command \texttt{python verify\_cubic.py} certifies positivity on \(8674\) intervals in \(t\), with maximum subdivision depth \(16\).
\begin{lstlisting}[language=Python,lineskip=-0.6pt]
"""Verify the cubic inequality for the three-dimensional harmonic measure bound."""

from fractions import Fraction

from flint import arb, ctx, fmpq

ctx.prec = 112
TAU = Fraction(99, 500)
SLOPE = Fraction(329, 500)
TARGET = Fraction(4, 53)
POSITIVE_TAIL = Fraction(128)


def ball(q):
    return arb(fmpq(q.numerator, q.denominator))


def coefficients(lo, hi):
    """Enclose the coefficients of P(t, p) - SLOPE * (p - TARGET * t)."""
    t = ball(lo).union(ball(hi))
    if hi <= TAU:
        g = arb(1)
    else:
        assert lo >= TAU
        g = ball(TAU) / t
    j0 = g * (1 - g.log())
    j1 = g * (1 - g / 2)
    return (
        g * (1 - t) + ball(SLOPE * TARGET) * t,
        g * (2 - t) + t * j0 - ball(SLOPE),
        g * (5 - t) / 4 + (t * j1 - j0) / 2,
        (g - j1) / 4,
    )


def value_and_slope(coeff, p):
    a, b, c, d = coeff
    return a + p * (b + p * (c + p * d)), b + p * (2 * c + 3 * p * d)


def positive(coeff, lo, hi, depth):
    u, v = ball(lo), ball(hi)
    left, left_slope = value_and_slope(coeff, u)
    right, right_slope = value_and_slope(coeff, v)
    width = v - u
    bernstein = (left, left + width * left_slope / 3,
                 right - width * right_slope / 3, right)
    if all(b > 0 for b in bernstein):
        return True
    if depth == 0:
        return False
    mid = (lo + hi) / 2
    return (positive(coeff, lo, mid, depth - 1)
            and positive(coeff, mid, hi, depth - 1))


def tail_positive(coeff):
    _, _, c, d = coeff
    p = ball(POSITIVE_TAIL)
    value, slope = value_and_slope(coeff, p)
    return all(a > 0 for a in (value, slope, c + 3 * p * d, d))


def certify():
    pending = [(Fraction(0), TAU, 0), (TAU, Fraction(2), 0)]
    accepted, maximum_depth = 0, 0
    while pending:
        lo, hi, depth = pending.pop()
        coeff = coefficients(lo, hi)
        if tail_positive(coeff) and positive(coeff, Fraction(-2), POSITIVE_TAIL, 12):
            accepted += 1
            maximum_depth = max(depth, maximum_depth)
            continue
        if depth >= 26:
            raise ArithmeticError((lo, hi))
        mid = (lo + hi) / 2
        pending.extend(((lo, mid, depth + 1), (mid, hi, depth + 1)))
    print(f"Certified the entire half-line p >= -2 on {accepted} "
          f"aperture intervals, maximum depth {maximum_depth}.")


if __name__ == "__main__":
    certify()
\end{lstlisting}

\end{document}